\documentclass[10pt,letterpaper]{article}
\usepackage[hmargin=.92in,vmargin=.89in,headheight=15pt]{geometry}
\usepackage[T1]{fontenc}
\usepackage{lmodern}
\usepackage{amsmath,amssymb,amsthm,mathtools}
\usepackage{enumitem}
\usepackage{microtype}
\usepackage[hidelinks]{hyperref}
\hypersetup{pdftitle={Translation periods of power maps and the structure of nilperiod rings},pdfauthor={Charles Burnette}}

\newtheorem{theorem}{Theorem}[section]
\newtheorem{lemma}[theorem]{Lemma}
\newtheorem{proposition}[theorem]{Proposition}
\newtheorem{corollary}[theorem]{Corollary}

\theoremstyle{definition}
\newtheorem{example}[theorem]{Example}
\theoremstyle{remark}
\newtheorem{remark}[theorem]{Remark}

\DeclareMathOperator{\Nil}{Nil}
\DeclareMathOperator{\Per}{Per}
\DeclareMathOperator{\im}{im}
\DeclareMathOperator{\Map}{Map}
\DeclareMathOperator{\Ann}{Ann}
\DeclareMathOperator{\lcm}{lcm}
\DeclareMathOperator{\diag}{diag}
\newcommand{\F}{\mathbb F}
\newcommand{\Z}{\mathbb Z}
\newcommand{\gen}[1]{\langle #1\rangle}
\newcommand{\Id}{\mathrm{id}}
\setlist[enumerate]{label=\textup{(\roman*)},leftmargin=2.3em,itemsep=1pt,topsep=4pt}
\numberwithin{equation}{section}

\allowdisplaybreaks[2]
\title{Translation periods of power maps\\and the structure of nilperiod rings}

\author{Charles Burnette\\Department of Mathematics\\Xavier University of Louisiana\\
New Orleans, LA 70125\\\texttt{cburnet2@xula.edu}}
\date{}
\begin{document}
\setlength{\abovedisplayskip}{6.5pt plus 2pt minus 3pt}
\setlength{\belowdisplayskip}{6.5pt plus 2pt minus 3pt}
\setlength{\abovedisplayshortskip}{2pt plus 2pt}
\setlength{\belowdisplayshortskip}{5pt plus 2pt minus 2pt}
\maketitle

\begin{abstract}
An element $a$ of an associative ring $R$ is a period of the power map $x\mapsto x^n$ if $(x+a)^n=x^n$ for all $x\in R$. We prove that in a local ring with infinite residue division ring of characteristic $p>0$, the periods of $x\mapsto x^n$ depend only on the largest power of $p$ dividing $n$. The maximal ideal need not be nilpotent.

A period of cubing generates an ideal whose fourth power is zero. The bound four is sharp. Even when every nilpotent is a period of fourth powers, a square-zero element can generate a nonnilpotent ideal.

We call $R$ nilperiod if every nilpotent is a period of some power map. In such a ring the nilpotents form both the bounded nilradical and the prime radical. We characterize nilperiod rings with or without unity. A finite ring is nilperiod if and only if its idempotents are central. In this case we determine all the exponents for which the periods are precisely the nilpotents and count the distinct power maps so obtained.

For a nilpotent ideal $I$ of a ring with unity, the $R/I$-bimodule $I/I^2$ determines whether some power map is constant on the cosets of $I$. For a prescribed exponent even the associated graded ring need not suffice.

When $R$ has a unity, $I^2=0$ and $R/I$ is a perfect field, an element of $I$ is a period of $x\mapsto x^n$ if and only if it is killed by $n$ and commutes with all $n^{\text{th}}$ powers. If the field is imperfect of characteristic $p$ and $p\mid n$, the least dimension of $I$ for which this test can fail is the largest power of $p$ dividing $n$.
\end{abstract}


\section{Introduction}

Let $R$ be an associative ring and let $n$ be a positive integer. By a \emph{translation period} or \emph{period} of the power map $P_n(x)=x^n$ on $R$ we mean an element $a\in R$ such that
\begin{equation}\label{eq:identity}
                    (x+a)^n=x^n\qquad\text{for all }x\in R.
\end{equation}
Write $\Per_n(R)$ for the set of these periods. It is a subgroup of the additive group $R^+$ of $R$. For if $a,b\in\Per_n(R)$, then $(x-b+a)^n=(x-b)^n=x^n$ for every $x\in R$. Taking $x=0$ in \eqref{eq:identity} gives $a^n=0$. Thus every period is nilpotent.

Our rings need not be commutative or have a unity. Write $R_1=R$ if $R$ has a unity. Otherwise let $R_1=\Z\oplus R$ be the Dorroh unitization with identity $(1,0)$. In either case $x^0=1$ in $R_1$.

Let $I$ be an ideal of $R$. Unless otherwise specified, our ideals are two-sided. The residue of $x$ modulo $I$ determines $x^n$ itself if and only if $I\subseteq\Per_n(R)$. Indeed, this is precisely the condition that the rule $x+I\mapsto x^n$ define a function from $R/I$ to $R$.

Write $\Nil(R)$ for the set of nilpotents of $R$. The sum of two nilpotents need not be nilpotent. There is no such difficulty in adding periods of power maps. For instance, the sum of a period of cubing and a period of fourth powers is a period of twelfth powers. Indeed, $\Per_m(R)\subseteq\Per_n(R)$ whenever $m$ divides $n$, so any two periods have a common exponent. In \cite{Burnette} we called $R$ \emph{nilperiod} if
\[
                      \Nil(R)=\bigcup_{n\geq1}\Per_n(R).
\]
The difficulty is in multiplying a period by an arbitrary element of the ring. We conjectured in \cite[Conjecture~2.6]{Burnette} that every nilperiod ring is an NI-ring, i.e., one in which $\Nil(R)$ is an ideal. We proved this for PI-algebras and finite rings \cite[Theorem~2.9 and the remarks following Corollary~2.10]{Burnette}.

There is a short way to settle the conjecture. If $a\in\Per_n(R)$, then $x$ and $x+a$ both commute with their common $n^{\text{th}}$ power. Subtracting, we get $ax^n=x^na$ for every $x\in R$. A theorem of Felzenszwalb \cite{Felzenszwalb} applied to the inner derivation induced by $a$ in each prime quotient puts $a$ in the prime radical $\Nil_*(R)$. Thus every nilperiod ring is $2$-primal, i.e., $\Nil(R)=\Nil_*(R)$.

For $a\in\Nil(R)$ let $\nu(a)$ be the least $d\geq1$ with $a^d=0$. We prove directly in Theorem~\ref{thm:main} that
\[
                 (ar)^{n(\nu(a)-1)}=(ra)^{n(\nu(a)-1)}=0
                 \qquad(0\ne a\in\Per_n(R),\ r\in R).
\]
The bound is independent of $r$. Consequently, in a nilperiod ring the bounded nilradical $B(R)$ also coincides with $\Nil(R)$.

In a power of $ar$ the same $r$ occurs between successive copies of $a$. Even if we let the intervening factors vary, four copies of a period of cubing suffice to give zero. Writing $\gen a$ for the ideal generated by $a$, we see by Theorem~\ref{prop:small} that if $a\in\Per_3(R)$ then $\gen a^4=0$. Even in a finite local ring we cannot replace four by three. For fourth powers an automorphism of order two gives a local ring in which
\[
            \Per_4(R)=\Nil(R)\qquad\text{and}\qquad
            ar_1a\cdots r_ja\ne0\quad(j\geq1)
\]
for a suitable sequence $r_1,r_2,\ldots$ and a single $a$ with $a^2=0$. Thus $a$ belongs to $B(R)$ but lies outside the Wedderburn radical $W(R)$, the sum of the nilpotent ideals. Though a nilperiod ring need not be strongly $2$-primal in the sense of Nielsen and Szabo \cite{NielsenSzabo}, its quotient by $W(R)$ always is (Corollary~\ref{cor:wedderburn}).

A finite ring, with or without a unity, is nilperiod if and only if its idempotents are central. In this case one exponent will do for all the nilpotents. For instance, let $R$ be finite and local with maximal ideal $I$ and residue field $K$. Let $K_0$ be the subfield of elements of $K$ whose left and right actions on $I/I^2$ agree. Write $\exp(1+I)$ for the exponent of the group of principal units and put
\[
       b=\max_{a\in I}\nu(a),\qquad d=[K^\times:K_0^\times],
       \qquad e=\exp(1+I).
\]
Then
\[
             \Per_n(R)=I\quad\text{if and only if}\quad
             n\geq b\quad\text{and}\quad de\mid n.
\]
In Theorem~\ref{thm:localexact}\textup{(i)} we obtain this result assuming only that $K$ is finite and $I$ is nilpotent.

Suppose instead that $R$ is local with maximal ideal $I$ and that $K=R/I$ is an infinite division ring of characteristic $p>0$. Write $n$ in the form
\[
          n=p^\alpha m,\qquad \alpha\in\Z_{\geq0},\quad m\geq1,\quad p\nmid m.
\]
The exponent $\alpha$ is the \emph{$p$-adic valuation} $v_p(n)$ of $n$. The \emph{$p$-part} of $n$ is $r=p^\alpha$, the largest power of $p$ dividing $n$. By Theorem~\ref{thm:localexact}\textup{(ii)},
\[
                       \Per_n(R)=\Per_r(R),
\]
even when $I$ is not nilpotent. For instance, $72=3^2\cdot8$, so $v_3(72)=2$ and the $3$-part of $72$ is $9$. Thus $P_{72}$ and $P_9$ have the same periods when $p=3$. If $p\nmid n$, then $r=1$ and the only period is zero.

In a ring with unity, a nilpotent $a$ is a period of some power map if and only if it has finite additive order and commutes with every $m^{\text{th}}$ power for some $m$. Without a unity even an element of infinite additive order can be a period. We retain the commutation condition, but for the same $m$ we need only have $hx^ma=0$ for some positive integer $h$ independent of $x$ (Theorem~\ref{thm:criterion}).

For a nilpotent ideal $I$ of a ring with unity, the $R/I$-bimodule $I/I^2$ determines whether $I\subseteq\Per_n(R)$ for \emph{some} $n$. For a \emph{given} $n$ even the multiplication in the associated graded ring need not determine this inclusion. In Section~\ref{sec:lift} we lift periods one power of $I$ at a time.

Finally, suppose $R$ has a unity, $I^2=0$ and $R/I$ is a field $K$ of characteristic $p>0$. Since $I^2=0$, the products $xa$ and $ax$ for $a\in I$ depend only on $s=x+I$. Write them as $sa$ and $as$, respectively. If $a$ is a period of $P_n$, we must have $na=0$ and $s^na=as^n$ for every $s\in K$. These conditions suffice in every such extension and for every $n$ if and only if $K$ is perfect. If $K$ is imperfect and $p\mid n$, the least possible dimension of $I$ over $K$ for which the test fails is $p^{v_p(n)}$, whether we take the dimension on the left or on the right (Theorem~\ref{thm:perfectiff}). Over each imperfect field there is even a nilperiod ring with $I^2=0$ for which no one exponent works for all of $I$.

\section{The bounded nilradical}\label{sec:bounded}

Recall that the lower nilradical $\Nil_*(R)$, also called the prime radical, is the intersection of all the prime ideals of $R$. A ring is called $2$-primal if $\Nil_*(R)=\Nil(R)$ (see \cite{Marks}). Following Nielsen \cite{Nielsen}, we denote the bounded nilradical of $R$ by
\[
       B(R)=\{a\in R:\text{there is an }m\geq1
                       \text{ such that }(ar)^m=0\text{ for all }r\in R\}.
\]
By Levitzki's theorem \cite{Levitzki}, a semiprime ring has no nonzero nil right ideal of bounded index (see also \cite[Lemma~5]{Klein} and \cite[\S1]{Nielsen}). In particular, $B(R)\subseteq\Nil_*(R)$. Indeed, if $a\in B(R)$ and $S=R/\Nil_*(R)$, then $\bar a S$ is a nil right ideal of bounded index, so $\bar a S=0$. Even in the absence of a unity this gives $\bar a S\bar a=0$, whence $\bar a=0$.

Suppose $a$ is nilpotent and commutes with every $n^{\text{th}}$ power. In each prime homomorphic image of $R$ the inner derivation determined by the image of $a$ annihilates all $n^{\text{th}}$ powers. If the derivation were nonzero, we would have $n>1$ and the image ring would be commutative by \cite[Theorem~2]{Felzenszwalb}, a contradiction. Thus the image of $a$ is a central nilpotent in a prime ring and is zero. This puts $a$ in $\Nil_*(R)$.

For a period we can bound the nilpotency indices of all the products $ar$ at once. To see where the period identity enters, suppose first that $a^2=0$ and $a$ commutes with all $n^{\text{th}}$ powers. Then $(ar)^na=a(ar)^n=0$ (cf.\ \cite[p.~149]{Nada}), whence $(ar)^{n+1}=0$. If $a$ is a period of $P_n$, we can lower $n+1$ to $n$.

\begin{theorem}\label{thm:main}
Suppose $0\ne a\in\Per_n(R)$ and put $d=\nu(a)$. Then
\begin{equation}\label{eq:bound}
                 (ar)^{n(d-1)}=(ra)^{n(d-1)}=0
                 \qquad(r\in R).
\end{equation}
For every $n$ we have $\Per_n(R)\subseteq B(R)\subseteq\Nil_*(R)$.
\end{theorem}
\begin{proof}
Here $n,d\geq2$. Fix $r\in R$ and put $y=ar$. Since $a$ commutes with $y^n$, we have
\[
                y^{ni}a^{d-i}=0\qquad(0\leq i\leq d-2).
\]
Indeed, the assertion for $i=0$ is just $a^d=0$, and for $i>0$ the expression on the left is $y^{n(i-1)}a^{d-i+1}ry^{n-1}$. In particular $y^{n(d-2)}a^2=0$.

Multiply $(y+a)^n-y^n=0$ on the left by $y^{n(d-2)}$. In every word with an $a$ before the last position we encounter either $a^2$ or $ay=a^2r$. The multiplier commutes with both letters, so it kills each such word. This leaves
\[
                  0=y^{n(d-2)}y^{n-1}a=y^{n(d-1)-1}a.
\]
Multiplication on the right and on the left by $r$ gives the two equalities. The assertion about the radicals follows from the definition of $B(R)$ and Levitzki's theorem.
\end{proof}

\begin{corollary}\label{cor:conjecture}
Every nilperiod ring is $2$-primal and hence is an NI-ring. In fact, for such a ring,
\[
                     \Nil(R)=B(R)=\Nil_*(R).
\]
\end{corollary}
\begin{proof}
By Theorem~\ref{thm:main}, $\Nil(R)\subseteq B(R)\subseteq\Nil_*(R)$ whenever $R$ is nilperiod. The prime radical of any ring is nil.
\end{proof}

There is another restriction on the nilpotents when $R$ has a unity. For $a\in R$ let $\Ann_l(a)=\{x\in R:xa=0\}$.

\begin{proposition}\label{prop:fieldimage}
Suppose that $R$ is nilperiod and has a unity. If $0\ne a\in\Nil(R)$, then every maximal left ideal $M$ containing $\Ann_l(a)$ is two-sided and $R/M$ is a field whose characteristic divides every $j$ for which $a\in\Per_j(R)$.
\end{proposition}
\begin{proof}
Fix $r\in R$. By Corollary~\ref{cor:conjecture}, $ra$ is nilpotent. Choose $n$ so that $a$ and $ra$ are both periods of $P_n$. Both commute with every $n^{\text{th}}$ power, so
\[
          (x^nr-rx^n)a=x^n(ra)-r(x^na)=(ra)x^n-r(ax^n)=0\qquad(x\in R).
\]
Thus $x^nr-rx^n\in M$ for every $x$.

Suppose that $b\in M$ but $br\notin M$. Then $r\notin M$. Since $Rbr+M=R$, we can choose $s\in R$ such that $sbr-r\in M$. Put $x=sb$. Since $M$ is a left ideal and $xr-r\in M$,
\[
                    x^nr-r=\sum_{i=0}^{n-1}x^i(xr-r)\in M.
\]
Also $x\in M$, so $(rx^{n-1})x\in M$. Since $x^nr-rx^n\in M$, it follows that $x^nr\in M$ and hence $r\in M$, a contradiction.

Consequently $M$ is two-sided and $R/M$ is a division ring. The inner derivation induced by $r+M$ annihilates every $n^{\text{th}}$ power in $R/M$. As before, $r+M$ is central by \cite[Theorem~2]{Felzenszwalb}. Since $r$ was arbitrary, $R/M$ is a field.

Finally, if $a\in\Per_j(R)$, then $0=(1+a)^j-1=(j1_R+af(a))a$ for some $f\in\Z[t]$. Hence $j1_R+af(a)\in\Ann_l(a)\subseteq M$. Since $a+M$ is nilpotent in a field, $a\in M$. Thus $j1_R\in M$, as desired.
\end{proof}

Since $\Ann_l(a)$ is proper when $a\ne0$, such an $M$ exists. If $R$ is \emph{local}, i.e., it has a unity and a unique maximal left ideal, then $M$ must be its Jacobson radical. Thus a local ring with noncommutative residue division ring is nilperiod if and only if it is reduced.

Recall that $R$ is \emph{periodic} if each element has only finitely many distinct powers and \emph{weakly periodic} if each is the sum of a nilpotent and a \emph{potent} element, i.e., an element $b$ such that $b^m=b$ for some $m>1$. In \cite{Burnette} we observed that the conjecture would make the commutator ideal of a weakly periodic nilperiod ring nil. We get a little more.

\begin{corollary}\label{cor:weak}
If $R$ is weakly periodic and nilperiod, then $R$ is periodic, $R/\Nil(R)$ is reduced and commutative, and the commutator ideal of $R$ is locally nilpotent.
\end{corollary}
\begin{proof}
As in \cite[(2.6)]{Burnette}, write $x=b+a$, where $b^m=b$ for some $m>1$ and $a\in\Per_n(R)$ for some $n$. Then
\[
                 x^{mn}=(b^n)^m=b^n=x^n.
\]
Notice that we did not have to assume that $a$ and $b$ commute. By Corollary~\ref{cor:conjecture}, $\Nil(R)$ is an ideal. In $R/\Nil(R)$ we have $\bar x=\bar b$, so $\bar x^m=\bar x$. Since every element of the quotient is potent, the quotient is reduced and, by Jacobson's theorem \cite{Jacobson}, commutative. Thus the commutator ideal lies in the locally nilpotent ideal $\Nil_*(R)$ \cite[\S1]{Nielsen}.
\end{proof}

\section{Periods and the Wedderburn radical}\label{sec:ideal}

Recall that the \emph{Wedderburn radical} $W(R)$ is the sum of the nilpotent ideals of $R$. Since a finite sum of nilpotent ideals is nilpotent, $a\in W(R)$ if and only if $\gen a$ is nilpotent. We have
\[
                  W(R)\subseteq B(R)\subseteq\Nil_*(R).
\]
By Theorem~\ref{thm:main} every period belongs to $B(R)$. In \eqref{eq:bound} we had the \emph{same} $r$ between successive copies of $a$. For $a\in W(R)$ we need all sufficiently long products
\[
                        ar_1ar_2a\cdots r_ja
\]
to vanish, regardless of how $r_1,\ldots,r_j$ are chosen. If $R$ has no unity, we must also allow any of the $r_i$'s to be omitted. Conversely, if all these products vanish for some fixed $j$, then $\gen a^{j+1}=0$, since each element of $\gen a^{j+1}$ is an integral linear combination of such products with possible factors on the outside.

If every element of $R$ has cube zero, then every element of $R$ is a period of cubing. In the relatively free associative algebra over an infinite field subject to $x^3=0$, any word in which a letter occurs more than three times vanishes, whereas $x_1^2x_2^2x_1\ne0$ (see \cite[Lemma~1(1)--(2)]{Lopatin}, where these assertions are credited to \cite{Lopatin04}). For the vanishing it suffices that the repeated letter be a period of cubing. There is no restriction on the characteristic.

\begin{theorem}\label{prop:small}
If $a\in\Per_2(R)$, then $\gen{a}^2=0$. If $a\in\Per_3(R)$ and $d=\nu(a)$, then
\[
           axaxa=0,\qquad (ax)^d=(xa)^d=0\quad(x\in R),\qquad \gen{a}^4=0.
\]
If, in addition, $a^2=0$, then $\gen{a}^3=0$. The bound $d$ for $d=2,3$ and the bound four for $d=3$ are best possible, even for finite rings with unity. In the square-zero case the bound three is attained in a ring without unity. For a square-zero period of cubing in a ring with unity we already have $\gen a^2=0$ (Remark~\ref{rem:cubic}).
\end{theorem}
\begin{proof}
In the first case $a^2=0$ and $ax+xa=0$ for all $x\in R$. Thus $axa=-xa^2=0$.

The assertions for cubing are clear if $a=0$. Now let $0\ne a\in\Per_3(R)$. Since $a^3=0$, we have $Q(x)+L(x)=0$, where
\[
       Q(x)=x^2a+xax+ax^2,\qquad L(x)=xa^2+axa+a^2x.
\]
We have to be a little careful here. Substituting $-x$ for $x$ tells us that $2Q(x)=2L(x)=0$, and we may not be able to cancel the two. Since $L$ is additive, however, $Q(x+y)-Q(x)-Q(y)=0$, i.e.,
\begin{equation}\label{eq:polar}
         F(x,y):=xya+yxa+xay+yax+axy+ayx=0.
\end{equation}
Substitute $y=xa$ and multiply on the left by $a$. Collecting terms, with $axaxa$ occurring twice, gives
\[
 0=aF(x,xa)=aQ(x)a+Q(ax).
\]
Since $Q=-L$, this gives $0=-aL(x)a-L(ax)$. Of the three terms of $aL(x)a$ only $a^2xa^2$ can survive, since $a^3=0$. Hence $a^2xa^2+L(ax)=0$, where $L(ax)=axa^2+a^2xa$. Multiplication on the right by $a$ gives $a^2xa^2=0$, since $L(ax)a=axa^3+a^2xa^2=a^2xa^2$. Thus $L(ax)=0$, or
\begin{equation}\label{eq:pair}
                         axa^2=-a^2xa.
\end{equation}
Applying \eqref{eq:pair} with $x^2$ in place of $x$ gives $L(ax^2)=0$. Also $aQ(x)a=-aL(x)a=-a^2xa^2=0$. Consequently,
\[
                 0=aQ(x)a=axaxa+L(ax^2)=axaxa,
\]
whence $(ax)^3=(xa)^3=0$.

Suppose for a moment that $a^2=0$. Put $G(x)=Q(x)+axa$. Since $0=aG(x)=ax^2a+(ax)^2$ and $0=G(x)a=(xa)^2+ax^2a$, we have
\[
                  b:=(ax)^2=(xa)^2=-ax^2a.
\]
Since $2L(x)=0$, we have $2b=(2axa)x=0$. Since $a$ commutes with $x^3$, we have $ax^4=x^3ax$, and hence
\[
          0=G(x^2)-x^2G(x)=ax^2a-x^2axa=-b-xb.
\]
Here $x^2axa=x(xa)^2=xb$. Thus $xb=-b$, whence $x^6b=b$. Also $ax^3a=x^3a^2=0$, so $0=G(x^3)=3x^6a$. Using $b=x^6b=x^6(ax)^2$ gives $3b=(3x^6a)xax=0$. Hence $b=0$.

To allow the intervening factors to vary, put $y=az$ in \eqref{eq:polar} and multiply on the left by $a$. Two terms cancel by \eqref{eq:pair}, leaving
\[
                        axaza=-a^2z(xa+ax).
\]
If $a^2=0$, this gives $\gen{a}^3=0$, since omitting either $x$ or $z$ puts two $a$'s together. In general, multiplying by $a$ on the left gives $a^2xaza=0$. Therefore, for any $v\in R$,
\[
          axazava=-a^2z(xa+ax)va=-a^2(zx)ava-a^2za(xv)a=0.
\]
Both terms vanish by $a^2xaza=0$, first with $zx,v$ in place of $x,z$, and then with $z,xv$ in their place. If one of $x,z,v$ is omitted, use \eqref{eq:pair} to move the adjacent pair of $a$'s to the far left. If two or more are omitted, use $a^3=0$ and $a^2Ra^2=0$. Thus $\gen{a}^4=0$. For the bound $d$ simply take $a=t$ and $x=1$ in $\F_3[t]/(t^d)$ for $d=2,3$.
\end{proof}

The next example shows that the bound four for $\gen a$ is best possible even in a finite local ring.

\begin{example}\label{ex:cubic}
Let $V$ be the free associative algebra without unity over $\F_3$ on $a$ and $b$, and let $J$ be the ideal generated by $V^5$ and the cubes of the elements of $V$. We claim that $a^2ba\notin J$.

For $g\in V$ let $\varphi(g)$ be the coefficient of $a^2ba$ less that of $aba^2$. To see that $\varphi(J)=0$, write $f=L+Q+\cdots$, where $L$ and $Q$ are the parts of degrees one and two. The only expressions that need concern us are
\[
                aL^3,\quad L^3a,\quad L^2Q+LQL+QL^2.
\]
Indeed, a $b$ at either end contributes nothing, and two or more outside letters give degree at least five. The two words have the same coefficient in each of $aL^3$ and $L^3a$. In the last sum, if $L=ua+vb$ and $Q=\alpha a^2+\beta ab+\gamma ba+\delta b^2$, the coefficient of either word is
\[
                    uv\alpha+u^2(\beta+\gamma).
\]
Thus $\varphi$ vanishes on $J$, whereas $\varphi(a^2ba)=1$.

Adjoin a unity over $\F_3$ to $V/J$. The resulting ring is finite and local, since $V/J$ is nilpotent and the residue ring is $\F_3$. For $\lambda\in\F_3$ and $z\in V/J$ we have $(\lambda+z)^3=\lambda$. Thus every nilpotent is a period of cubing, yet $\gen a^3$ contains the nonzero image of $a^2ba$.
\end{example}

\begin{remark}\label{rem:cubic}
There is a small difference between rings with and without unity in the square-zero case. If $a\in\Per_3(R)$ and $a^2=0$, subtracting the identity obtained at $-x$ from the one at $x$ gives $2axa=0$. If $R$ has a unity, then $(1+a)^3=1$ gives $3a=0$, so that $axa=0$ and $\gen{a}^2=0$. For an example without a unity, write $E_{ij}$ for the standard basis matrices and consider the strictly upper triangular $4\times4$ matrices $X$ over $\F_2$ satisfying $X_{12}+X_{23}+X_{34}=0$. The first superdiagonal of a product of two such matrices is zero. Hence they form a ring in which $X^3=X_{12}X_{23}X_{34}E_{14}=0$. Take $a=E_{12}+E_{34}$ and $x=E_{12}+E_{23}$. Then $a^2=0$ but $axa=E_{14}\ne0$.
\end{remark}

Following Nielsen and Szabo \cite[Definition~2.1]{NielsenSzabo}, we call $R$ \emph{strongly $2$-primal} if each nilpotent generates a nilpotent ideal. A ring can fail to be strongly $2$-primal even when \emph{every} nilpotent is a period of fourth powers.

Hannah \cite[p.~55, remark following Proposition~3]{Hannah} gave an example of a nil ring of bounded index in which a square-zero standard basis matrix generates a nonnilpotent ideal. We use an automorphism of order two to get an example in which the fourth power of each element is determined by its residue modulo the radical.

\begin{example}\label{ex:fourth}
Over $\F_2$ take the commutative algebra
\[
     A=\F_2[x_1,y_1,x_2,y_2,\ldots]/(x_i^2,y_i^2:i\geq1)
\]
and let $H$ be the ideal generated by the indeterminates (cf.\ \cite[\S5]{Nagata}). Every $u\in A$ has square equal to its constant term $\bar u$. Let $\sigma$ interchange $x_i$ and $y_i$ for each $i$. Form the skew group ring
\[
      R=A\oplus A\tau,\qquad \tau^2=1,\qquad \tau u=\sigma(u)\tau\quad(u\in A).
\]
These rules give an associative multiplication since $\sigma^2=\Id$. The homomorphism $u+v\tau\mapsto\bar u+\bar v$ onto $\F_2$ has kernel $N=\F_2(1+\tau)+H+H\tau$.

For $X=u+v\tau$ we have
\[
             X^2=\bar u+v\sigma(v)+(u+\sigma(u))v\tau.
\]
The first two terms are central. The last has square zero, since $u+\sigma(u)$ is fixed by $\sigma$ and belongs to $H$. Hence $X^4=\bar u+\bar v$. Every element outside $N$ has fourth power one and is therefore a unit. Every element of $N$ has fourth power zero. Thus $R$ is local and $\Per_4(R)=\Nil(R)=N$.

Put $a=1+\tau$. Then $a^2=0$ and $ax_i a=(x_i+y_i)a$. It follows that
\begin{equation}\label{eq:long}
             ax_1a\cdots x_ja=(x_1+y_1)\cdots(x_j+y_j)a\ne0
                  \qquad(j\geq1),
\end{equation}
since the coefficient of $x_1\cdots x_j$ in the first coordinate is one. Thus $a\notin W(R)$.
\end{example}

By Theorem~\ref{prop:small}, four is the least exponent for which a period can lie outside the Wedderburn radical.

\subsection*{Factoring out the Wedderburn radical}
In the preceding example the image of $a$ modulo $W(R)$ generates a square-zero ideal. More generally, if $R$ is nilperiod, each nilpotent of $R/W(R)$ generates a nilpotent ideal.

The bounded nilradical $B(R)$ is itself an ideal \cite[\S1]{Nielsen}. By a theorem of Klein \cite{KleinSum} (see also \cite[\S1]{Nielsen}), $B(R)/W(R)\subseteq W(R/W(R))$. If $R$ has no unity, pass to $R_1=\Z\oplus R$. For $a\in B(R)$ and $u\in R_1$ we have $(au)^2=a(uau)\in aR$, so $a\in B(R_1)$. Conversely, $B(R_1)$ maps to zero in $\Z$, and a bound valid for multipliers in $R_1$ is valid for those in $R$. Thus $B(R_1)=B(R)$. Also $W(R_1)=W(R)$, since every ideal of $R$ is an ideal of $R_1$ and every nilpotent ideal of $R_1$ maps to zero in $\Z$. Likewise, $R_1/W(R)\cong\Z\oplus(R/W(R))$ and the projection onto $\Z$ kills every nilpotent ideal. Thus $W(R_1/W(R))=W(R/W(R))$.
\begin{corollary}\label{cor:wedderburn}
If $R$ is nilperiod, then $R/W(R)$ is nilperiod and strongly $2$-primal. In fact,
\[
             \Nil(R/W(R))=W(R/W(R)).
\]
\end{corollary}
\begin{proof}
Put $W=W(R)$. If $(x+W)^k=0$, then $x^k\in W$ is nilpotent, so $x$ is nilpotent. Since \eqref{eq:identity} passes to homomorphic images, $R/W$ is nilperiod. By Corollary~\ref{cor:conjecture} and Klein's theorem,
\[
  \Nil(R/W)=\Nil(R)/W=B(R)/W\subseteq W(R/W)\subseteq\Nil(R/W).
\]
This proves the second assertion as well.
\end{proof}

In Example~\ref{ex:fourth} we can compute $W(R)$ explicitly. For a finite set $T$ of subscripts put $J_T=(x_i,y_i:i\in T)$ in $A$. Since $\sigma(J_T)=J_T$, the set $U_T=J_T+J_T\tau$ is an ideal of $R$ and $U_T^k=J_T^k+J_T^k\tau$. Thus $U_T^{2|T|+1}=0$. Taking the union gives $H+H\tau\subseteq W(R)$. But $W(R)\subseteq N=\F_2a+H+H\tau$ and $a\notin W(R)$, so
\[
                   W(R)=H+H\tau,\qquad R/W(R)\cong\F_2[t]/(t^2).
\]

If one exponent $n$ works for all the nilpotents, we can say more. Put $N=\Nil(R)=\Per_n(R)$. The ring $R$ has index at most $n$, i.e., $x^n=0$ for every nilpotent $x$. Applying Hannah's theorem \cite[Proposition~3]{Hannah} to the nil subring $N$ of $R$ gives $N^n\subseteq W(R)$. Thus $N/W(R)$ is itself nilpotent.

\section{Criteria for nilperiod rings}\label{sec:finite}

In a finite nilperiod ring one power map will do for all the nilpotents. For each nilpotent choose an exponent for which it is a period and take a common multiple of these exponents. In an infinite ring this can fail even if the nilpotents form a square-zero ideal (Example~\ref{ex:nonuniform}).

\subsection*{Periodic rings}

Recall that a ring is \emph{abelian} if every idempotent is central. For instance, a local ring is abelian.

\begin{proposition}\label{prop:idempotents}
If every nonzero square-zero element of $R$ is a period of some power map, then $R$ is abelian.
\end{proposition}
\begin{proof}
Let $e,x\in R$ with $e^2=e$. As in the proof of Bell's Theorem~3 \cite[p.~2]{Bell}, put $a=ex-exe$. Since $ea=a$ and $ae=0$, we have $a^2=0$ and $(e+a)^2=e+a$. Hence $e+a=(e+a)^n=e^n=e$ for some $n\geq1$. Thus $ex=exe$. Likewise $xe=exe$.
\end{proof}

If $R$ is periodic, then for each $x\in R$ there are positive integers $i$ and $j$ such that $x^{i+j}=x^i$. Taking a multiple $k$ of $j$ with $k\geq i$ gives $x^{2k}=x^k$. If $R$ is finite, a common multiple of the $k$'s will do for every $x$. The existence of this common idempotent power is all we shall need of finiteness. For instance, the infinite ring of Example~\ref{ex:fourth} over $\F_2$ satisfies $x^8=x^4$.

\begin{theorem}\label{thm:common}
Suppose that for some positive integer $m$, $x^m$ is idempotent, i.e., $x^{2m}=x^m$, for every $x\in R$. The following are equivalent.
\begin{enumerate}
\item $R$ is nilperiod.
\item Every nonzero square-zero element of $R$ is a period of some power map.
\item $R$ is abelian.
\item $\Per_m(R)=\Nil(R)$.
\end{enumerate}
\end{theorem}
\begin{proof}
In view of Proposition~\ref{prop:idempotents} we need only prove that (iii) implies (iv). Suppose that $R$ is abelian. Since $x^{2m}=x^m$ for all $x$, $R$ is periodic. In the terminology of \^Ohori, $R$ is normal. By his theorem \cite[Theorem~3(2), p.~50]{Ohori}, $\Nil(R)$ is an ideal, even in the absence of a unity (cf.\ \cite[Theorem~2]{Badawi}).

For $a\in\Nil(R)$ and $x\in R$ the central idempotents $e=x^m$ and $f=(x+a)^m$ agree modulo $\Nil(R)$. Consequently $e-ef$ and $f-ef$ are nilpotent idempotents, so $e=ef=f$. Thus $a\in\Per_m(R)$. The reverse inclusion follows by taking $x=0$.
\end{proof}

\begin{corollary}\label{cor:finite}
A finite ring is nilperiod if and only if it is abelian, or, equivalently, if and only if it is isomorphic to
\begin{equation}\label{eq:decomp}
                        A\times L_1\times\cdots\times L_t,
\end{equation}
where $A$ is a finite nil ring and the $L_i$ are finite local rings with unity. Either $A$ or the list of local factors may be omitted. If $R$ has a unity, then $A=0$.
\end{corollary}
\begin{proof}
The equivalence of the first two conditions follows from Theorem~\ref{thm:common}. The decomposition of finite abelian rings with unity into local rings is well known (see, e.g., \cite[Lemma~2.8(1)]{Szabo}). Without a unity one can apply \^Ohori's lemma \cite[Lemma~1]{Ohori} to each indecomposable summand. We give the short argument here.

Suppose that $R$ is abelian. Choose a family $e_1,\ldots,e_t$ of pairwise orthogonal nonzero idempotents of largest possible cardinality. Put $e=e_1+\cdots+e_t$, with $e=0$ if $t=0$. The isomorphism in \eqref{eq:decomp} is given by
\[
       x\longmapsto (x-ex,e_1x,\ldots,e_tx),
       \qquad A=\{x\in R:ex=0\},\quad L_i=e_iR.
\]
Since the $e_i$'s are central and pairwise orthogonal, the indicated map is a ring homomorphism. Its inverse is addition. The ring $A$ has no nonzero idempotent, for otherwise we could enlarge our family. Thus $A=0$ if $R$ has a unity. Since each of its elements has an idempotent power, $A$ is nil. Similarly, a nontrivial idempotent $f$ of $L_i$ would allow us to replace $e_i$ by $f$ and $e_i-f$. Thus every element of $L_i$ has a power equal to $0$ or $e_i$. In the former case its difference from $e_i$ is a unit, and in the latter case it is itself a unit. This is the usual criterion for $L_i$ to be local \cite[\S19]{Lam}. Conversely, all the idempotents of \eqref{eq:decomp} are central.
\end{proof}

\subsection*{Strongly periodic rings}
We next consider abelian periodic rings in which the indices of the nilpotents are bounded. If $R$ is abelian and periodic, then $N=\Nil(R)$ is an ideal by \^Ohori's theorem. If $R$ has \emph{bounded index}, i.e., $a^d=0$ for all $a\in N$ and some fixed $d\geq1$, then $(ar)^d=0$ for every $r\in R$, so $N=B(R)=\Nil_*(R)$. The inclusion $W(R)\subseteq N$ can still be proper.

Here one must distinguish between two versions of a definition of Chen and Sheibani. In their published paper \cite[p.~516]{ChenSheibani}, $P(R)$ denotes the Wedderburn radical. However, in the preprint version of \cite{ChenSheibani}, it denoted the prime radical. We use the published definition of strong periodicity. There is also a difference in terminology. On p.~522 of \cite{ChenSheibani} a ring is called strongly $2$-primal if all its homomorphic images are $2$-primal. As in Section~\ref{sec:ideal}, we follow Nielsen and Szabo \cite[Definition~2.1]{NielsenSzabo} and require $\Nil(R)=W(R)$.

A ring $R$ with unity is \emph{strongly periodic} if for each $x\in R$ there is a potent $b$ such that $xb=bx$ and $x-b\in W(R)$. For periodic rings this amounts to requiring that $\Nil(R)=W(R)$ (cf.\ \cite[Theorem~3.3]{ChenSheibani}). Indeed, choose $m\geq1$ such that $e=x^m$ is idempotent. Then $b=ex$ commutes with $x$ and
\[
                   b^{m+1}=b,\qquad (x-b)^m=(1-e)x^m=0.
\]
This proves the sufficiency. Conversely, if $R$ is strongly periodic, the image of any nilpotent in $R/W(R)$ is both nilpotent and potent, and hence zero.

Chen and Sheibani \cite[Lemma~3.15, p.~526]{ChenSheibani} assert that every abelian periodic ring of bounded index is strongly periodic. For rings with unity their assertion holds for index at most three and can fail at index four.

\begin{samepage}
\begin{proposition}\label{prop:strong}
Let $J$ be a two-sided ideal of a ring $R$. If $z^3=0$ for every $z\in J$, then $\gen a^4=0$ in $R$ for every $a\in J$.

In particular, an abelian periodic ring with unity in which every nilpotent has cube zero is strongly periodic. The exponent four in $\gen a^4=0$ is best possible, even for finite local rings. If we replace $z^3=0$ for all nilpotents by $z^4=0$, strong periodicity can fail, even when $x^8=x^4$ for all $x\in R$.
\end{proposition}
\end{samepage}
\begin{proof}
Fix $a\in J$. If we take $J$ itself for our ring, then $a$ is a period of cubing. The difficulty is that the factors between successive copies of $a$ need not belong to $J$.

For $r\in R_1$ put $C(r)=a^2ra+ara^2$. By \eqref{eq:pair} applied in $J$, we have $C(z)=0$ for all $z\in J$. In particular, $0=C(ra)=a^2ra^2$, so $aC(r)=C(r)a=0$. Since $ar,ra\in J$, we have $(ar)^3=(ra)^3=0$. Expanding the cubes of $a+ar$ and $a+ra$ in $J$ gives
\[
 \begin{aligned}
  0&=(a+ar)^3=C(r)+C(r)r+arara,\\
  0&=(a+ra)^3=C(r)+rC(r)+arara.
 \end{aligned}
\]
Thus $C(r)$ commutes with $r$. Replacing $r$ by $r+z$, where $z\in J$, and using $C(r+z)=C(r)$, we see that $C(r)$ commutes with every element of $J$.

For $u,v,w\in R_1$ put $T(u,v,w)=auavawa$. We have
\[
       T(r,r,w)=-C(r)(1+r)wa=0,\qquad
       T(w,r,r)=-aw(1+r)C(r)=0.
\]
Indeed, $(1+r)wa$ and $aw(1+r)$ belong to $J$, so in each case we can move $C(r)$ to the other end. Replacing $r$ by a sum, we see that interchanging two successive arguments of $T$ changes the sign. In particular, $T(r,w,r)=-T(w,r,r)=0$, even in characteristic two. Thus a repetition anywhere gives zero.

Put $y=uavaw\in J$. Then $y^2=uT(v,wu,v)w=0$ and
\[
       yay=uT(v,w,u)vaw=uT(w,u,v)vaw=uawT(u,v,v)w=0.
\]
Consequently,
\[
 0=(a+y)^3=a^2y+aya+ya^2=T(1,u,v)w+T(u,v,w)+uT(v,w,1).
\]
Take $v=1$. The first and last terms vanish, so $T(u,1,w)=0$. By interchange, $T$ vanishes whenever any one of its arguments is $1$. Returning to the last display, we get $T(u,v,w)=0$ for arbitrary $u,v,w\in R_1$. Since $\gen a=R_1aR_1$, we have $\gen a^4=0$.

If $R$ is abelian and periodic with unity, take $J=\Nil(R)$ by \^Ohori's theorem. Under the hypothesis on cubes we get $\Nil(R)=W(R)$, as desired. In Example~\ref{ex:cubic} every nilpotent has cube zero, yet $a^2ba\ne0$. This takes care of sharpness.

For the last assertion take $R$ as in Example~\ref{ex:fourth}. This ring is local and satisfies $x^8=x^4$. Every nilpotent has fourth power zero, whereas for $X=x_1+a$ we have $X^2=(x_1+y_1)\tau$ and the first coordinate of $X^3$ is $x_1+y_1\ne0$. By \eqref{eq:long}, $a\notin W(R)$, so $R$ is not strongly periodic.
\end{proof}

The hypothesis that $J$ be two-sided is essential. In Example~\ref{ex:fourth}, let $r=u+v\tau$ and $w=u+v$. Then $ara=(w+\sigma(w))a$. Since $w+\sigma(w)$ is central and has square zero, $(ar)^3=0$. Yet $a\in aR$ and $\gen a$ is not nilpotent.

The point at issue in \cite[Theorem~3.1]{ChenSheibani} is the assertion just before the theorem that local nilpotence of an ideal implies nilpotence of $RxR$ for each element $x$ of the ideal. In a locally nilpotent ideal each finite subset generates a nilpotent \emph{subring}. In forming the ideal $RxR$ we are free to use multipliers from all of $R$.

\begin{corollary}\label{cor:strongfailure}
There is a local ring $R$ with $x^8=x^4$ for all $x\in R$ in which $\Nil(R)=J(R)$ is locally nilpotent, $R/J(R)$ is a field of two elements and every potent element of $R/J(R)$ lifts to a potent element of $R$, yet $R$ is not strongly periodic. Here $J(R)$ denotes the Jacobson radical.
\end{corollary}
\begin{proof}
Take $R$ as in Example~\ref{ex:fourth}. Then $J(R)=N$ and $0,1$ lift to themselves. Given a finite subset of $N$, choose a finite set $T$ containing all the subscripts occurring in the coefficients of its elements. The given elements all belong to $\F_2a+U_T$, whose square is contained in $U_T$. Since $U_T^{2|T|+1}=0$, the subring generated by the given elements is nilpotent. But $a\notin W(R)$ by \eqref{eq:long}.
\end{proof}

In \cite[Theorem~3.1]{ChenSheibani} strong periodicity is asserted to be equivalent both to periodicity with $\Nil(R)$ a locally nilpotent ideal and to potency of $R/J(R)$ with lifting of potent elements and local nilpotence of $J(R)$. Thus the implications (2) $\Rightarrow$ (1) and (3) $\Rightarrow$ (1) both fail. The same example disposes of the sufficiency in three other assertions of the published paper.

\begin{enumerate}
\item In \cite[Corollary~3.4]{ChenSheibani} the ring is required to be weakly periodic, with $J(R)$ locally nilpotent and every prime ideal completely prime. Here $x=\lambda 1_R+X$ with $\lambda\in\F_2$ and $X\in N$. Also every prime ideal contains $N=\Nil_*(R)$ and hence equals $N$, since $R/N$ is a field.
\item In \cite[Proposition~4.4]{ChenSheibani} the ring is $J$-clean-like and $J(R)$ is locally nilpotent. Indeed, in the same expression for $x$, the element $\lambda 1_R$ is potent and $x-\lambda 1_R\in J(R)$.
\item In \cite[Corollary~4.9]{ChenSheibani} the ring is periodic, right or left quasi-duo, with $J(R)$ locally nilpotent. Here the only maximal left ideal and the only maximal right ideal are both $N$, a two-sided ideal.
\end{enumerate}

On the other hand, the application of Lemma~3.15 in \cite[Theorem~3.16]{ChenSheibani} needs only index two, for which Proposition~\ref{prop:strong} suffices. Our example satisfies the conclusion of the preprint version of \cite{ChenSheibani}, since $N=\Nil_*(R)$.

\subsection*{Rings without unity}

In \cite[Theorem~2.3]{Burnette} we showed that a ring in which the nilpotents are central and of finite additive order is nilperiod. Without a unity we cannot insist on finite additive order. Take the ideal $(t)$ in $\Z[t]/(t^3)$ as our ring. Then $t$ has infinite additive order and $t^2\ne0$, yet every element is a period of cubing. Here $x^2t=0$ for every $x$ in the ideal. More generally, we have the following criterion.

\begin{samepage}
\begin{theorem}\label{thm:criterion}
Let $a$ be a nilpotent of a ring $R$. Then $a$ is a period of some power map if and only if there are positive integers $m$ and $h$ such that
\begin{equation}\label{eq:criterion}
                   ax^m=x^ma,\qquad hx^ma=0\qquad(x\in R).
\end{equation}
Let $I$ be an ideal and let $b\geq1$ satisfy $z^b=0$ for all $z\in I$. If the same $m$ and $h$ work for every element of $I$, then $I\subseteq\Per_{mh\,b!}(R)$.
\end{theorem}
\end{samepage}
\begin{proof}
The equivalence is clear for $a=0$. Suppose $0\ne a\in\Per_n(R)$, so $n\geq2$. Fix $x\in R$ and put $v=x^n$. Then $v$ commutes with $a$. Since $a$ and $-a$ are both periods,
\[
          0=(v+a)^n-(v-a)^n=2nv^{n-1}a-a^3 f(v,a)
\]
for a polynomial $f$ with integer coefficients, evaluated in $R_1$. Only odd powers of $a$ occur in the difference. Iterating the equality gives
\[
             (2nv^{n-1})^ka=a^{2k+1}f(v,a)^k\qquad(k\geq1).
\]
Take $k=\lceil(\nu(a)-1)/2\rceil$. Then $h=(2n)^k$ and $m=n(n-1)k$ satisfy both conditions in \eqref{eq:criterion}.

Conversely, assume \eqref{eq:criterion}. For each $x$ the difference $(x+a)^m-x^m$ belongs to the ideal generated by $a$. We need a single power which kills all these differences. Following a device of Amitsur (see \cite[\S1]{Nielsen}), take the direct product $T=R^R$ and put $X=(x)_{x\in R}$ and $A=(a)_{x\in R}$. Then $A$ is nilpotent and commutes with every $m^{\text{th}}$ power in $T$. By the prime quotient argument in Section~\ref{sec:bounded}, $A\in\Nil_*(T)$. Consequently
\[
                   C=(X+A)^m-X^m\in\gen A
\]
is nilpotent, say $C^k=0$. Each word left after expanding the difference $C$ contains $A$. Since $X^m$ commutes with both letters and $hX^mA=0$, we have
\[
                       X^mC=CX^m,\qquad hX^mC=0.
\]
Take $N=h\,k!$. Then $N\geq k$ and $h$ divides $\binom Nj$ for $1\leq j<k$, since $j\binom Nj=N\binom{N-1}{j-1}$ and $j$ divides $k!$. Thus
\[
              (X+A)^{mN}-X^{mN}
                =\sum_{j=1}^{k-1}\binom Nj X^{m(N-j)}C^j=0.
\]
Reading the coordinates gives $a\in\Per_{mN}(R)$.

In the case of the ideal $I$ we can dispense with the direct product, since for $a\in I$ the difference $(x+a)^m-x^m$ belongs to $I$ and its $b^{\text{th}}$ power is zero. The same calculation with $k=b$ proves the last assertion.
\end{proof}

In particular, a ring is nilperiod if and only if each of its nilpotents satisfies \eqref{eq:criterion} for some $m$ and $h$ depending on the nilpotent. In a ring with unity the condition $hx^ma=0$ for every $x$ simply says that $ha=0$.

In prime characteristic $p$ there is a useful interpretation of the case $m=p^i$. Put $\delta_x(a)=ax-xa$. Since left and right multiplication by $x$ commute, $\delta_x^{p^i}(a)=ax^{p^i}-x^{p^i}a$. Thus, if $I$ is a nil ideal of bounded index, some $p$-power map is constant on its cosets if and only if $\delta_x^j(I)=0$ for some fixed $j$ and every $x\in R$. Indeed, one implication follows from the commutation of a period with every power of the indicated degree. For the other, take $p^i\geq j$. Then $(x+a)^{p^i}-x^{p^i}\in I$ commutes with $x^{p^i}$ when $a\in I$. Raising to any power of $p$ at least as large as the index of $I$ gives the assertion. This is an Engel condition on $I$. For the corresponding condition on $R$ and iterates of Frobenius see Riley \cite[Theorem~1.4]{Riley}.

\section{Common exponents and local rings}\label{sec:fields}

The decomposition of a finite nilperiod ring $R$ in Corollary~\ref{cor:finite} allows us to determine the exponents $n$ for which $\Per_n(R)=\Nil(R)$ by considering one factor at a time. In the nil factor $A$ we need $x^n=0$ for every $x\in A$. In each local factor the nilpotents form a nilpotent ideal $I$ and the residue ring is a field. Here we need the $n^{\text{th}}$ power map to be constant on the cosets of $I$.

For a nilpotent ideal $I$ of a ring with unity, the $R/I$-bimodule $I/I^2$ tells us whether there is \emph{some} exponent for which every element of $I$ is a period. The least such exponent need not be determined by this bimodule. When $R/I$ is a finite field we shall see what additional information determines all the exponents. In Section~\ref{sec:lift} we test whether an individual element of $I$ is a period for a prescribed $n$.

From here on rings have a unity and bimodules are unital unless otherwise specified. We use the convention $v_p(0)=\infty$. For positive integers $h,c$ put $\beta(h,1)=1$ and
\[
          \beta(h,c)=\prod_{p\mid h}p^{v_p(h)+\lfloor\log_p(c-1)\rfloor}
                  \qquad(c\geq2).
\]

\begin{theorem}\label{thm:uniform}
Let $R$ be a ring with unity and $I$ an ideal of $R$ such that $I^c=0$ for some $c\geq1$. Put $S=R/I$. There is an $n\geq1$ with $I\subseteq\Per_n(R)$ if and only if we can find positive integers $h,d$ satisfying
\begin{equation}\label{eq:slide}
                  hu=0,\qquad s^du=us^d
                  \qquad(s\in S,\ u\in I/I^2).
\end{equation}
For any such $h$ and $d$ we may take $n=dh^{c-1}$. If $hI=0$, we may take $n=d\beta(h,c)$. In particular, if $R$ has prime characteristic $p$, the second condition in \eqref{eq:slide} suffices and we may take $n=dp^{\lceil\log_p c\rceil}$. If $S$ is semiprime, then $\Per_n(R)=I$ for each of the indicated choices of $n$.
\end{theorem}
\begin{proof}
Suppose that $I\subseteq\Per_n(R)$. For $a\in I$, $(1+a)^n=1$ gives $na\in I^2$. Also, $a$ commutes with $x^n$ for all $x\in R$. Reducing modulo $I^2$ gives \eqref{eq:slide} with $h=d=n$.

Conversely, \eqref{eq:slide} holds on $I^j/I^{j+1}$ for every $j\geq1$ as soon as it holds on $I/I^2$. Indeed, $hI\subseteq I^2$ gives $hI^j\subseteq I^{j+1}$. Moving $x^d$ past each of $a_1,\ldots,a_j\in I$ in succession, we get
\[
           x^da_1\cdots a_j\equiv a_1\cdots a_jx^d\pmod{I^{j+1}},
\]
since at each interchange the error belongs to $I^2$ and is multiplied by $j-1$ other elements of $I$.

If $c=1$, there is nothing to prove. Let $c\geq2$ and put $y=(x+a)^d$ and $z=x^d$, where $a\in I$ and $x\in R$. Though $y$ and $z$ need not commute, multiplication by $y$ on the left commutes with multiplication by $z$ on the right. This allows us to use the binomial theorem. Denote left multiplication by $y$ and right multiplication by $z$ on $R^+$ by $L_y$ and $R_z$, respectively, and put $\Delta=L_y-R_z$. We have $\Delta(1)=y-z\in I$ and
\[
                 \Delta(w)=(y-z)w+zw-wz\in I^{j+1}
                          \qquad(w\in I^j,\ j\geq1).
\]
Thus $\Delta^j(1)\in I^j$ for $j\geq1$. Now $y^N=L_y^N(1)=(R_z+\Delta)^N(1)$ and $z^N=R_z^N(1)$. Since $\Delta$ and $R_z$ commute,
\begin{equation}\label{eq:operator}
 y^N-z^N=\big((R_z+\Delta)^N-R_z^N\big)(1)
      =\sum_{j=1}^{\min\{N,c-1\}}\binom Nj\Delta^j(1)z^{N-j}.
\end{equation}
Before truncation this is the noncommutative binomial formula in Wyss \cite[Theorem~1, (9)]{Wyss} with $A=y-z$ and $B=z$.

Since $hI^j\subseteq I^{j+1}$, we have $h^{c-j}I^j=0$. Thus the $j^{\text{th}}$ term of \eqref{eq:operator} vanishes if $h^{c-j}\mid\binom Nj$. Take $N=h^{c-1}$ and use $j\binom Nj=N\binom{N-1}{j-1}$. For every prime $p$ dividing $h$ and every $1\leq j\leq\min\{N,c-1\}$ we have
\[
 v_p\binom Nj\geq(c-1)v_p(h)-v_p(j)\geq(c-j)v_p(h),
\]
since $v_p(j)\leq j-1$. Thus $h^{c-j}\mid\binom Nj$ and $y^N=z^N$. If $hI=0$, we need only $h\mid\binom Nj$, for $1\leq j\leq\min\{N,c-1\}$. For $N=\beta(h,c)$ this follows from the same calculation, since $v_p(j)\leq\lfloor\log_p(c-1)\rfloor$ for every $p\mid h$. In characteristic $p$, $\beta(p,c)=p^{\lceil\log_p c\rceil}$. Finally, every period in $R$ maps to a period in $S$, and $\Per_n(S)=0$ if $S$ is semiprime, by Theorem~\ref{thm:main}.
\end{proof}

Both bounds can be attained with $d=1$. We begin with the case $hI=0$. For $c,h\geq2$, take the upper triangular $c\times c$ matrices over $\Z/h\Z$ with constant diagonal and let $I$ consist of the strictly upper triangular ones. For $X=\sum_{i=1}^{c-1}E_{i,i+1}$ the $j^{\text{th}}$ superdiagonal of $(1+X)^n$ consists of copies of $\binom nj$. Thus $(1+X)^n=1$ implies that $n$ is a period of $\binom{x}{c-1}$ modulo $h$, by Vandermonde's convolution. The least positive period is $\beta(h,c)$ by Z\k{a}bek \cite[Theorems~2 and~3, pp.~41--42]{Zabek}.

Now take $R=\Z/p^c\Z$ for an odd prime $p$ and $I=pR$. Again $d=1$ will do and $pI\subseteq I^2$. This time the least exponent is $p^{c-1}$. Theorem~\ref{thm:uniform} gives the sufficiency. For the necessity, successive applications of the binomial theorem give $v_p((1+p)^{p^j}-1)=j+1$, so $1+p$ has order $p^{c-1}$ modulo $p^c$.

\subsection*{Local rings and their residue division rings}
Suppose now that $I^c=0$ and $K=R/I$ is a division ring. Then $I=\Nil(R)$ and every element outside $I$ is a unit since inverses lift modulo $I$. Thus $R$ is local. If $I\ne0$ and $R$ is nilperiod, Proposition~\ref{prop:fieldimage} tells us that $K$ must be a field. If $\operatorname{char}K=0$, there are no nonzero periods. Indeed, if $a\in\Per_n(R)$, then $0=(1+a)^n-1=a(n1_R+af(a))$ for some $f\in\Z[t]$, and the second factor is a unit. If $\operatorname{char}K=p>0$, then $p1_R\in I$ and we may take $h=p$ in \eqref{eq:slide}, whatever the characteristic of $R$.

For $K=\F_q$ of characteristic $p$ we can take $d=q-1$, so $\Per_{(q-1)p^{c-1}}(R)=I$, even if $I$ is infinite. This exponent need not be the least one. For an early example of a power map constant on the cosets of the maximal ideal see Bell \cite[p.~3]{Bell} on the rings of Corbas \cite[Construction~A]{Corbas}.

Over a perfect residue field we can characterize when $\Per_n(R)=I$ for a given $n$ without assuming that $I$ is nilpotent. Recall that a field $K$ of characteristic $p>0$ is \emph{perfect} if every element of $K$ is a $p^{\text{th}}$ power in $K$. We shall use the fact that the image of the center of a local ring in its residue field is a subfield. Indeed, a central representative of a nonzero residue is a unit and its inverse is central.

\begin{proposition}\label{prop:perfectcenter}
Let $R$ be a local ring with maximal ideal $I$ and perfect residue field $K$ of characteristic $p>0$. Let $F$ be the image of the center of $R$ in $K$. For $n\geq1$ write $n=rm$, where $r=p^{v_p(n)}$. Then $\Per_n(R)=I$ if and only if
\[
       a^n=0\quad(a\in I),\qquad u^n=1\quad(u\in1+I),\qquad
       (K^\times)^m\subseteq F^\times.
\]
If $K$ is infinite, the last condition amounts to $F=K$.
\end{proposition}
\begin{proof}
Suppose that $\Per_n(R)=I$. Taking $x=0$ and $x=1$ in \eqref{eq:identity} gives the first two conditions. In fact, every $n^{\text{th}}$ power in $R$ is central. Indeed, for $v\in R$ and a unit $w$ we have $wvw^{-1}-v\in I$, whence
\[
                 wv^nw^{-1}=(wvw^{-1})^n=v^n.
\]
Thus $v^n$ commutes with every unit and hence with every $x\in R$, since either $x$ or $1-x$ is a unit. As $K$ is perfect, $(K^\times)^m=(K^\times)^n\subseteq F^\times$.

Conversely, suppose the three conditions hold. For $u\in1+I$ we have
\[
                0=u^n-1=(u^r-1)\sum_{j=0}^{m-1}u^{rj}.
\]
The second factor is a unit, since its residue is $m\ne0$ in $K$. Thus $u^r=1$. For $a\in I$ and a unit $v$, choose a central representative $z$ of the common residue of $v^m$ and $(v+a)^m$ in $F^\times$. Both powers belong to $z(1+I)$, so $(v+a)^n=z^r=v^n$. For $v\in I$ both $n^{\text{th}}$ powers vanish. Every period belongs to $I$, since its image in $K$ is nilpotent.

For the last assertion we use only that $K$ is infinite, $p\nmid m$ and $F$ is a subfield containing all the $m^{\text{th}}$ powers. Then $F$ is infinite, since at most $m$ elements have any one $m^{\text{th}}$ power. For $s\in K$ the polynomial $(s+T)^m$ takes values in $F$ at every $t\in F$. Interpolation at $m+1$ such points puts its coefficients in $F$. In particular $ms\in F$, so $s\in F$.
\end{proof}

Suppose again that $I^c=0$ and $K=\F_q$ has characteristic $p$. We can now recover $F$ from the two actions of $K$ on $I/I^2$. Put $K_0=\bigcap_{u\in I/I^2}\{s\in K:su=us\}$. Each set in this intersection is a subfield, since the two actions commute and a nonzero $s$ with $su=us$ gives $s^{-1}u=us^{-1}$. The three numbers we shall need are
\begin{equation}\label{eq:localdata}
 b=\max_{a\in I}\nu(a),\qquad
 d=[K^\times:K_0^\times]=\frac{q-1}{|K_0|-1},\qquad
 e=\exp(1+I).
\end{equation}
The number $b$ takes care of the nonunits. The exponent $e$ of the group of principal units $1+I$ is the least positive integer for which $u^e=1$ for every $u\in1+I$. It exists even when $I$ is infinite. Indeed, $pI^j\subseteq I^{j+1}$ gives $(1+u)^p\in1+I^{j+1}$ for $u\in I^j$, $j\geq1$, so $e\mid p^{c-1}$. Finally, $d$ measures the discrepancy between the two actions of $K$ on $I/I^2$. Since $K^\times$ is cyclic, $d$ is the least positive integer for which every $d^{\text{th}}$ power in $K$ belongs to $K_0$. In particular, $d\mid q-1$ and $\gcd(d,e)=1$. If $I=0$, then $K_0=K$ and $b=d=e=1$, since $\nu(0)=1$.

\begin{samepage}
\begin{theorem}\label{thm:localexact}
Let $R$ be a local ring with maximal ideal $I$ and residue division ring $K=R/I$ of characteristic $p>0$.
\begin{enumerate}
\item Suppose that $K=\F_q$ and $I^c=0$ for some $c\geq1$. With $b,d$ and $e$ as in \eqref{eq:localdata},
\[
               \Per_n(R)=I\quad\text{if and only if}\quad n\geq b
                                      \quad\text{and}\quad de\mid n.
\]
The least such $n$ is $de\lceil b/(de)\rceil$. Moreover, the image of the center of $R$ in $K$ is $K_0$.
\item Suppose that $K$ is infinite. For every $n\geq1$, putting $r=p^{v_p(n)}$, we have
\[
                          \Per_n(R)=\Per_r(R).
\]
Consequently, the exponents which work for all of $I$, if any, are precisely the multiples of $p^j$ for some $j\geq0$.
\end{enumerate}
\end{theorem}
\end{samepage}
\begin{proof}
\textup{(i)} Let $F$ be the image of the center of $R$ in $K$. Clearly $F\subseteq K_0$. To see the reverse inclusion, put $N=dp^{c-1}$. Since $(K^\times)^d=K_0^\times$ and $pI\subseteq I^2$, Theorem~\ref{thm:uniform} gives $\Per_N(R)=I$. By the proof of Proposition~\ref{prop:perfectcenter} all $N^{\text{th}}$ powers are central. Moreover,
\[
                 (K^\times)^N=(K_0^\times)^{p^{c-1}}=K_0^\times,
\]
since raising to the $p^{\text{th}}$ power permutes $K_0$. Thus for each $\alpha\in K_0$ we can choose $t\in K$ with $t^N=\alpha$, taking $t=0$ for $\alpha=0$. If $v$ lifts $t$, then $v^N$ is a central representative of $\alpha$. Hence $F=K_0$.

Write $n=p^{v_p(n)}m$. In Proposition~\ref{prop:perfectcenter} the first condition says that $n\geq b$. As $a$ runs through $I$, $1+a$ runs through the group of principal units $1+I$, whose exponent is $e$. Thus the second condition says that $e\mid n$. By cyclicity of $K^\times$ the last condition says that $d\mid m$, or equivalently $d\mid n$, since $p\nmid d$. Now $\gcd(d,e)=1$ gives the assertion.

\begin{samepage}
\textup{(ii)} Here we need no assumption on the powers of $I$. Write $n=rm$ with $r=p^{v_p(n)}$ and $p\nmid m$. Let $a\in\Per_n(R)$. We have to show that
\[
                         D(x)=(x+a)^r-x^r
\]
vanishes for every $x\in R$. We shall recover a unit multiple of $D(x)$ as a coefficient of a polynomial by interpolation. For the finitely many exceptional residues in a suitable subfield of $K$ we shall use finite differences.
\end{samepage}

Fix $x\in R$ and choose a maximal commutative subfield $L$ of $K$ containing $x+I$. Such a field exists by Zorn's lemma, starting with the subfield generated by $x+I$ over $\F_p$. We claim that $L$ is infinite. Otherwise write $L=\F_p(s)$. The centralizer of $s$ in $K$ is $L$, since any element commuting with $s$ generates a commutative subfield together with $L$. Left multiplication by $s$ on the right $L$-vector space $K$ is annihilated by the minimal polynomial of $s$ over $\F_p$. This polynomial splits over $L$ with distinct roots, so $K$ is the direct sum of finitely many eigenspaces. Indeed, the Lagrange interpolation polynomials for the roots give the projections onto these spaces. If $su=u\lambda$ and $sv=v\lambda$ for $u,v\ne0$ and $\lambda\in L$, then $uv^{-1}$ commutes with $s$, so $u\in Lv$. Each eigenspace would therefore be finite, contrary to the infinitude of $K$.

Let $E$ be the set of $s\in L$ for which
\[
                    1,s^n,s^{2n},\ldots,s^{(n-1)n}
\]
are not all distinct. This set is finite, being the union of the sets of roots of $X^{in}-X^{jn}$ for $0\leq i<j<n$.

We first show that $D(y)=0$ whenever $y+I\in L\setminus E$. In the central indeterminate $T$ put
\[
                    f(T)=(y+a+T)^n-(y+T)^n.
\]
The degree is at most $n-1$. Since $y^n=(y+a)^n$ commutes with both $y$ and $a$, we may substitute $1,y^n,\ldots,y^{(n-1)n}$ for $T$. By \eqref{eq:identity} each substitution gives zero. The differences of any two of these elements are units, since their residues are distinct. Thus the Vandermonde matrix is invertible over the commutative subring generated by these elements and the inverses of their differences. The matrix and its inverse act by left multiplication on columns over $R$. Thus all the coefficients of $f$ vanish, even though we have made no assumption about the commutativity of $R$. In particular, the coefficient of $T^{n-r}$ gives
\[
                         \binom nr D(y)=0.
\]
Since $(1+T)^n=(1+T^r)^m$ in $\F_p[T]$, we have $\binom nr\equiv m\pmod p$. Thus $\binom nr$ is a unit in $R$ and $D(y)=0$.

It remains to consider $x+I\in E$. Choose $h_1,\ldots,h_r\in R$ with residues in $L$ so that
\[
          x+\sum_{i\in U}h_i+I\in L\setminus E
          \qquad(\varnothing\ne U\subseteq\{1,\ldots,r\}).
\]
This is possible since at each step the sums already formed exclude only finitely many choices for the next residue and $L$ is infinite. Now
\[
 \sum_{U\subseteq\{1,\ldots,r\}}(-1)^{|U|}
          D\bigg(x+\sum_{i\in U}h_i\bigg)=0.
\]
Indeed, each word in $D(x)$ has at most $r-1$ copies of $x$. Before evaluating the words, regard the increments as distinct letters. In each word take the least $i$ for which $h_i$ is missing. Inserting $i$ in $U$ or deleting it gives the same word with the opposite sign. But all the summands for $U\ne\varnothing$ vanish by the choice of the $h_i$'s. Thus $D(x)=0$ in this case as well.

We have proved that $\Per_n(R)\subseteq\Per_r(R)$. The reverse inclusion follows from $r\mid n$. The least power of $p$ which works for $I$, if there is one, therefore divides every exponent which works, and each multiple of it works as well.
\end{proof}

The hypothesis that $K$ be infinite in part \textup{(ii)} is essential. For instance, $2$ and $6$ have the same $2$-part. Yet in $\Z/8\Z$ the periods of squaring are $0$ and $4$, whereas every even residue is a period of sixth powers.

In part \textup{(i)} we cannot always choose the central representatives to form a field. For instance, if $R=\Z/4\Z$ and $I=2R$, then $K_0=\F_2$, but the only nonzero idempotent in $R$ has additive order four.

For finite $R$ with $I\ne0$, choose a basis $u_1,\ldots,u_\ell$ of $I/I^2$ as in \cite[Proposition~16]{DKM}. Let $\sigma_i$ be the automorphisms of $K$ induced by the signature \cite[Definition~17]{DKM}. As in Example~\ref{ex:skew}, we write $u_i s=\sigma_i(s)u_i$, or equivalently $su_i=u_i\sigma_i^{-1}(s)$. Thus $K_0$ is the common fixed field of the $\sigma_i$'s. If $q=p^f$ and $\sigma_i(s)=s^{p^{r_i}}$, we get
\[
          |K_0|=p^{\gcd(f,r_1,\ldots,r_\ell)}.
\]
In Theorem~\ref{thm:localexact}\textup{(i)} the residue field $K$ is finite, but $R$ may be infinite.

Each of the three conditions $n\geq b$, $e\mid n$ and $d\mid n$ is needed. In $\Z/8\Z$ all units have square one, yet $2^2\ne0$. In $\F_2[t]/(t^3)$ every element of $(t)$ has cube zero, yet $(1+t)^3\ne1$. In both instances $d=1$. Notice that squaring in the second ring has the nonzero period $t^2$, since $(x+t^2)^2=x^2$, but $t$ itself is not a period. In Example~\ref{ex:skew} with $q=4$, $c=2$ and $\sigma(s)=s^2$, we have $b=e=2$ but $d=3$, so squaring will not do.

\begin{corollary}\label{cor:allfinite}
Let $R$ be a finite ring, possibly without unity. If some idempotent of $R$ is not central, then $\Per_n(R)\ne\Nil(R)$ for every $n$. Otherwise write $R$ as in \eqref{eq:decomp}, put $b=\max_{a\in\Nil(R)}\nu(a)$ and let $d_i,e_i$ be the integers in \eqref{eq:localdata} for the maximal ideal of $L_i$. Recall that $\nu(0)=1$ and that $d_i e_i=1$ if $L_i$ is a field. Put $D=\lcm_i(d_ie_i)$, with $D=1$ if there are no local factors. Then
\[
              \Per_n(R)=\Nil(R)\quad\text{if and only if}\quad n\geq b
                                      \quad\text{and}\quad D\mid n.
\]
\end{corollary}
\begin{proof}
Apply Proposition~\ref{prop:idempotents} and Corollary~\ref{cor:finite}. The maximal ideal of each $L_i$ is nilpotent and the residue division ring is a field by Wedderburn's little theorem. Apply Theorem~\ref{thm:localexact}\textup{(i)} in each $L_i$. In the nil factor $A$ we need only have $x^n=0$ for all $x\in A$. Thus the maximum defining $b$ takes account of $A$ as well as the maximal ideals of the $L_i$'s.
\end{proof}

Distinct exponents in Corollary~\ref{cor:allfinite} can give the same power map. To count the maps we reduce the exponents modulo the orders of the multiplicative groups of the residue fields.

\begin{corollary}\label{cor:count}
Let $R$ be a finite ring, possibly without unity, with central idempotents. In Corollary~\ref{cor:allfinite} let $q_i$ be the order of the residue field of $L_i$ and put $L=\lcm_i(q_i-1)$, taking $L=1$ for an empty list. There are precisely $L/\gcd(L,D)$ distinct power maps on $R$ for which $\Nil(R)$ is the group of periods.
\end{corollary}
\begin{proof}
Take two exponents $m,n$ as in Corollary~\ref{cor:allfinite}, say $m\geq n$. If $P_m=P_n$, reduction to the cyclic multiplicative groups of the residue fields gives $m\equiv n\pmod L$.

Conversely, let $L\mid m-n$. If $J_i$ is the maximal ideal of $L_i$, then $v^{q_i-1}\in1+J_i$ for every unit $v$ of $L_i$. Now $q_i-1\mid L\mid m-n$ and $e_i\mid D\mid m-n$. Since $e_i$ is a power of the characteristic of $L_i/J_i$, it is relatively prime to $q_i-1$. Thus $(q_i-1)e_i\mid m-n$. It follows that $v^m=v^n$. Both powers vanish on $J_i$ and on $A$, so $P_m=P_n$. The multiples of $D$ represent $L/\gcd(L,D)$ residue classes modulo $L$ and we can take a representative of each as large as we please.
\end{proof}

For $\Z/8\Z$ we have $b=3$, $D=2$ and $L=1$. All even exponents from four on give the same function. Here we are counting the maps for which \emph{every} nilpotent is a period. If we ask only for a nonzero period, we pick up one more map, namely $P_2$. Indeed, $(x+4)^2=x^2$, whereas $2^2\ne0$. For odd $n$ and even $a$ we have $(1+a)^n=1+a$, so there is no nonzero period.

Adjoin a direct factor $\F_5$. Only $L$ changes, to four. Now there are two maps, represented by $P_4$ and $P_6$. Indeed, $P_4(0,2)=(0,1)$ and $P_6(0,2)=(0,4)$.

In Example~\ref{ex:fourth} use just the pair $x_1,y_1$. The resulting subring has $2^8$ elements and $(b,d,e)=(4,1,4)$, since $X=x_1+a$ has index four and $1+X$ has order four. Thus precisely the multiples of four work. Since $X^4\in\F_2$ for every $X$ in the original ring, all these exponents give the same map even on that ring.

\begin{example}\label{ex:skew}
Let $\F_q$ have characteristic $p$ and let $\sigma$ be an automorphism of $\F_q$ with fixed field of order $q_0$. For $c\geq2$ take $R=\F_q[t;\sigma]/(t^c)$, where $ts=\sigma(s)t$ for $s\in\F_q$, and put $I=(t)$. For a matrix representation of these rings see Raghavendran \cite[Theorems~3 and~4]{Ragh}. Here $b=c$, since $I^c=0$ and $t^{c-1}\ne0$. Comparing $st$ and $ts$ modulo $I^2$ shows that $K_0$ is the fixed field of $\sigma$. Since $(1+u)^{p^j}=1+u^{p^j}$ for every $u\in I$, taking $u=t$ gives $e=p^{\lceil\log_p c\rceil}$. By Theorem~\ref{thm:localexact}\textup{(i)} the least exponent for $I$ is
\[
                        \frac{q-1}{q_0-1}\,p^{\lceil\log_p c\rceil}.
\]
The prime characteristic bound in Theorem~\ref{thm:uniform} is attained even when the two actions on $I/I^2$ are different.

For instance, take $q=4$, $\sigma(s)=s^2$ and $c=3$. For $R$ and $R/I^2$ the triples $(b,d,e)$ are $(3,3,4)$ and $(2,3,2)$, respectively. Thus the least exponent is twelve in $R$ and six in $R/I^2$. In fact, no nonzero period of the sixth power map on $R/I^2$ lifts to one on $R$. For $\alpha,\gamma\in\F_4$,
\[
 (\alpha t+\gamma t^2)^2=\alpha^3t^2,\qquad
 (1+\alpha t+\gamma t^2)^6=(1+\alpha^3t^2)^3=1+\alpha^3t^2.
\]
Thus $\alpha$ must be zero. Conversely, $I^2$ is central and has square zero, so $\Per_6(R)=I^2$.

For $c=4$ the element $t^2$ is central and has square zero, so it is a period of squaring. But for $\omega\in\F_4\setminus\F_2$ we have
\[
                 (t+\omega t^2)^2-t^2=(\omega^2+\omega)t^3=t^3\ne0.
\]
Thus even in a finite nilperiod ring the periods of a given power map need not form an ideal.
\end{example}

We shall also use the \emph{trivial extension} $S\ltimes M$ of a ring $S$ by an $S$-bimodule $M$. Its additive group is $S^+\oplus M$ and
\[
                   (s,u)(t,v)=(st,sv+ut).
\]
We identify $M$ with the square-zero ideal $0\oplus M$.

For instance, take $K=\overline{\F_2}$ and give $M=K$ its usual left action and the right action $u\cdot s=us^2$. Every element of $R=K\ltimes M$ lies in a finite subring, so $R$ is periodic. It is also local and hence abelian. A nonzero period of $P_n$ would have the form $(0,u)$ with $u\ne0$. Commuting it with $(s,0)^n$ gives $s^nu=us^{2n}$ for every $s$ in an infinite field, an impossibility. Thus periodicity alone will not do in Theorem~\ref{thm:common}.

\section{Periods of a prescribed power map}\label{sec:lift}

The bimodule $I/I^2$ suffices to decide whether a common exponent exists (Theorem~\ref{thm:uniform}). For a prescribed $n$ we may need more information. In Example~\ref{ex:skew} with $q=4$ and $c=3$ every element of $I/I^2$ was a period of sixth powers on $R/I^2$, yet only the zero class lifted to a period on $R$.

Let $I$ be an ideal of $R$ with $I^c=0$, where $c\geq2$. The associated graded ring is
\[
                 \operatorname{gr}_I R=\bigoplus_{j\geq0} I^j/I^{j+1},
                 \qquad I^0=R,
\]
where the product of classes represented by $u\in I^i$ and $v\in I^j$ is $uv+I^{i+j+1}$. Even this graded ring need not tell us whether $I\subseteq\Per_n(R)$.

\begin{proposition}\label{prop:graded}
Let $n\geq2$, let $p$ be a prime divisor of $n$ and put $r=p^{v_p(n)}$. Let $R$ be a commutative ring with unity of characteristic $p$. If $I^{r+1}=0$, then $I\subseteq\Per_n(R)$ if and only if every element of degree one in $\operatorname{gr}_I R$ has $r^{\text{th}}$ power zero.

There are finite commutative local $\F_p$-algebras $B_0,B_1$ whose maximal ideals $I_0,I_1$ both have nilpotency index $r+2$ and for which
\[
 \operatorname{gr}_{I_0}B_0\cong\operatorname{gr}_{I_1}B_1
 \quad\text{as graded algebras},\qquad
 \Per_n(B_0)=I_0,\qquad [I_1:\Per_n(B_1)]=p.
\]
\end{proposition}
\begin{proof}
Write $n=rm$, where $p\nmid m$. In a commutative ring with unity of characteristic $p$, an element $a$ is a period of $P_n$ if and only if $a^r=0$. Indeed, this condition suffices by the binomial theorem. Conversely, $a^n=0$ and
\[
                   0=(1+a^r)^m-1=a^r(m+a^r b)
\]
for some $b$, and the second factor is a unit. For $a\in I$ the $r^{\text{th}}$ power of $a+I^2$ in the graded ring is $a^r+I^{r+1}$. Thus if $I^{r+1}=0$, we can tell from the graded ring whether $a$ is a period.

Put $B=\F_p[y,z,w]/(y^r,z^2,w^2)$, $H=(y,z,w)$ and $v=y^{r-1}zw$. Since $r\geq2$ is a power of the characteristic, taking $r^{\text{th}}$ powers is a homomorphism which kills $y,z,w$. Thus $h^r=0$ for all $h\in H$. Yet $H^{r+1}=\F_p v\ne0$ and $Hv=0$. For $\delta=0,1$ put
\[
       B_\delta=B[x]/(xy,xz,xw,x^r-\delta v),\qquad I_\delta=(x,y,z,w).
\]
We chose $v$ of degree $r+1$ so that changing $x^r$ from $0$ to $v$ would go undetected in degree $r$.

As a vector space $B_\delta$ is the direct sum of $B$ and the span of $x,\ldots,x^{r-1}$. Indeed, first factor out the monic polynomial $x^r-\delta v$. The ideal generated by $xH$ in this quotient is just $\bigoplus_{i=1}^{r-1}Hx^i$, since $Hv=0$. Consequently,
\[
        I_\delta^j=H^j\oplus\operatorname{span}_{\F_p}\{x^i:j\leq i<r\}
        \qquad(j\geq1).
\]
Here $x^r=\delta v$ already belongs to $H^{r+1}$ and $x^{r+1}=0$. Thus $I_\delta^{r+1}=\F_pv\ne0$ and $I_\delta^{r+2}=0$. Since $B_\delta/I_\delta\cong\F_p$, $B_\delta$ is local. Denote the classes of $x,y,z,w$ in $I_\delta/I_\delta^2$ by $\bar x,\bar y,\bar z,\bar w$, respectively. Since $x^r\in I_\delta^{r+1}$, we have $\bar x^r=0$ in degree $r$. Sending $x,y,z,w$ in $B_0$ to these four classes gives a graded surjection of $B_0$ onto $\operatorname{gr}_{I_\delta} B_\delta$. It is an isomorphism, since
\[
  \dim_{\F_p}\operatorname{gr}_{I_\delta}B_\delta
    =\dim_{\F_p}B_\delta=4r+(r-1)=5r-1=\dim_{\F_p}B_0.
\]

Finally, for $a=h+\sum_{i=1}^{r-1}\alpha_i x^i\in I_\delta$, where $h\in H$ and $\alpha_i\in\F_p$, we have $a^r=\alpha_1\delta v$. Since periods are nilpotent, they lie in $I_\delta$. Hence $\Per_n(B_0)=I_0$, and the single condition $\alpha_1=0$ gives $[I_1:\Per_n(B_1)]=p$.
\end{proof}

For instance, when $n=p=2$ the graded dimensions are $1,4,3,1$. There are $256$ periods of squaring in $B_0$ and $128$ in $B_1$. In $B_1$ the class of $x$ is a period modulo $I_1^3$ but has no lift to a period in $B_1$. Indeed, $x^2=yzw\in I_1^3$, and every lift has the form $x+b$ with $b\in I_1^3$. Since $I_1^4=0$, we have $(x+b)^2=x^2\ne0$.

\subsection*{Lifting periods}

To find the periods lying in $I$, we start with zero modulo $I$ and lift periods from $R/I^k$ to $R/I^{k+1}$. The \emph{same} correction must work for every $x$. Its effect depends only on $x+I$, although the difference we wish to cancel may depend on $x+I^k$.

For $x,a\in R$ put
\[
 D_n(a)(x)=(x+a)^n-x^n,\qquad
 L_{n,x}(a)=\sum_{j=0}^{n-1}x^jax^{n-1-j}.
\]
The words in $D_n(a)(x)$ containing just one $a$ contribute $L_{n,x}(a)$. For instance, if $\epsilon$ is a central indeterminate with $\epsilon^2=0$, then $(x+a\epsilon)^n=x^n+L_{n,x}(a)\epsilon$. For $f(X)=X^n$, the assigned polynomial $\lambda_f(x,a)$ of Al-Maktry and El-Deken \cite[Lemma~3.10(1), arXiv version~3]{AlMaktry} is just $L_{n,x}(a)$. The same sum occurs even when the extension does not split and the two actions on the ideal differ.

Write $S=R/I$, $\bar x=x+I$ and $M_k=I^k/I^{k+1}$ for $1\leq k<c$. Since $I$ annihilates $M_k$ on either side, $M_k$ is an $S$-bimodule. For any unital $S$-bimodule $M$ put
\[
 L_{n,s}(u)=\sum_{j=0}^{n-1}s^jus^{n-1-j}\quad(s\in S,\ u\in M),
 \qquad K_n(S,M)=\bigcap_{s\in S}\ker L_{n,s}.
\]
The two actions commute but need not agree, even over a field. Write $\Map(X,M)$ for the additive group of functions from a set $X$ to $M$.

Let $\pi_k:R/I^k\to S$ be the natural map. We denote the effect of a correction $u\in M_k$ by $\Phi_{n,k}(u)$.

\begin{theorem}\label{thm:lifting}
Let $a\in I$ and suppose $a+I^k\in\Per_n(R/I^k)$, where $1\leq k<c$. For $z\in R/I^k$ take any representative $x\in R$ of $z$ and put
\[
 d_{n,k}(a)(z)=D_n(a)(x)+I^{k+1},\qquad
 \Phi_{n,k}(u)(z)=L_{n,\pi_k(z)}(u)\quad(u\in M_k).
\]
Then $d_{n,k}(a)\in\Map(R/I^k,M_k)$ and $\Phi_{n,k}$ is a homomorphism of $M_k$ into this group. For $b\in I^k$, the class $a+b+I^{k+1}$ is a period of $P_n$ on $R/I^{k+1}$ if and only if
\begin{equation}\label{eq:lift}
              \Phi_{n,k}(u)=-d_{n,k}(a),\qquad u=b+I^{k+1}\in M_k.
\end{equation}
The coset of $d_{n,k}(a)$ modulo $\im\Phi_{n,k}$ depends only on $a+I^k$. If a lift exists, the solutions of \eqref{eq:lift} form a coset of $K_n(S,M_k)$ in $M_k$.
\end{theorem}
\begin{proof}
By hypothesis $D_n(a)(x)\in I^k$. Replacing $x$ by $x+t$, where $t\in I^k$, introduces only words containing both $a$ and $t$, all in $I^{k+1}$. Thus $d_{n,k}(a)$ is well defined. Similarly, for $b\in I^k$, a word containing both $a$ and $b$ lies in $I^{k+1}$, and one containing two copies of $b$ lies in $I^{2k}\subseteq I^{k+1}$. Hence
\begin{equation}\label{eq:increment}
           D_n(a+b)(x)\equiv D_n(a)(x)+L_{n,x}(b)\pmod{I^{k+1}}.
\end{equation}
This gives \eqref{eq:lift} and shows that changing the representative $a$ changes $d_{n,k}(a)$ by an element of $\im\Phi_{n,k}$. Since $\pi_k$ is onto, the kernel of the additive map $\Phi_{n,k}$ is $K_n(S,M_k)$, which gives the last assertion.
\end{proof}
In particular, if $d_{n,k}(a)$ takes different values at two classes having the same image in $S$, no lift is possible. Indeed, every function in $\im\Phi_{n,k}$ takes the same value at these two classes.

To count the lifts, put $A_k=\Per_n(R/I^k)\cap(I/I^k)$ for $1\leq k\leq c$. Then $A_1=0$ and $A_c=\Per_n(R)\cap I$, which is all of $\Per_n(R)$ if $R/I$ is semiprime, by Theorem~\ref{thm:main}. At the first step we take $a=0$, so \eqref{eq:lift} gives $A_2=K_n(S,M_1)$. For $1\leq k<c$ the obstruction to lifting $\alpha=a+I^k\in A_k$ is the coset
\[
 \omega_k(\alpha)=d_{n,k}(a)+\im\Phi_{n,k}
       \quad\text{in }\Map(R/I^k,M_k)/\im\Phi_{n,k}.
\]
The map $\omega_k$ need not be additive (see Example~\ref{ex:triangle}). For $\gamma=b+I^k\in A_k$ let $\tau_\gamma$ act on functions by $(\tau_\gamma f)(z)=f(z+\gamma)$. Since $\gamma$ maps to zero in $S$, $\tau_\gamma$ fixes each element of $\im\Phi_{n,k}$ and acts on the quotient as well. From $D_n(a+b)(x)=D_n(a)(x+b)+D_n(b)(x)$ we get
\begin{equation}\label{eq:translation}
          \omega_k(\alpha+\gamma)=\tau_\gamma\omega_k(\alpha)+\omega_k(\gamma).
\end{equation}
Thus $\omega_k$ is a crossed homomorphism. Its zero fiber consists of just those classes in $A_k$ which lift, i.e., the image of $A_{k+1}$ under reduction.

The count in Corollary~\ref{cor:liftcount} is recursive. The individual factors need not be integers.

\begin{corollary}\label{cor:liftcount}
If $R$ is finite, then
\begin{equation}\label{eq:liftcount}
             |\Per_n(R)\cap I|=\prod_{k=1}^{c-1}
                        \frac{|K_n(S,M_k)|}{|\omega_k(A_k)|}.
\end{equation}
Here $|\omega_k(A_k)|$ counts the distinct obstructions, which need not form a subgroup.
\end{corollary}
\begin{proof}
Taking $\alpha=\gamma=0$ in \eqref{eq:translation} gives $\omega_k(0)=0$. Replacing $\alpha$ by $\alpha-\gamma$ gives
\[
             \omega_k(\alpha)-\omega_k(\gamma)=\tau_\gamma\omega_k(\alpha-\gamma).
\]
Since $\tau_\gamma$ is invertible, the fiber over $\omega_k(\gamma)$ is the coset $\gamma+\omega_k^{-1}(0)$. By Theorem~\ref{thm:lifting} each element of the zero fiber has $|K_n(S,M_k)|$ lifts. Thus
\[
 |A_{k+1}|=|K_n(S,M_k)|\,|\omega_k^{-1}(0)|
           =\frac{|K_n(S,M_k)|\,|A_k|}{|\omega_k(A_k)|}.
\]
Now use $|A_1|=1$ and $A_c=\Per_n(R)\cap I$.
\end{proof}

To find the $k^{\text{th}}$ denominator by direct enumeration we may have to examine all of $A_k$. We can instead find the subgroup of classes which lift by taking kernels of additive maps. The point is that each successive difference in $x$ introduces another factor from $I$ into every surviving word. On $\Map(R/I^k,M_k)/\im\Phi_{n,k}$ put $\Delta_\gamma=\tau_\gamma-\Id$ for $\gamma\in A_k$. Let $V_0=0$ and for $j\geq1$ let $V_j$ consist of the classes killed by every product of $j$ such differences. Put $H_j=\omega_k^{-1}(V_j)$.

We have $H_{\min\{n,k\}}=A_k$. Indeed, if we take differences in the directions of $b_1+I^k,\ldots,b_j+I^k$ with $b_i\in I$ and $b_i+I^k\in A_k$, each surviving word in the expansion of $D_n(a)(x)$ must contain $a$ and each of the $j$ increments. There is no room for all of them if $j=n$, and if $j=k$ the word belongs to $I^{k+1}$.

We have $V_{j-1}\subseteq V_j$ and $\Delta_\gamma V_j\subseteq V_{j-1}$ for $j\geq1$. In particular, $\tau_\gamma$ acts trivially on $V_j/V_{j-1}$ for every $\gamma\in A_k$. Thus, starting with $j=\min\{n,k\}$ and proceeding down to $j=1$, we get from \eqref{eq:translation} a homomorphism
\[
          H_j\longrightarrow V_j/V_{j-1},\qquad
          \alpha\longmapsto\omega_k(\alpha)+V_{j-1}
\]
with kernel $H_{j-1}$. This gives $H_0$, the subgroup we want, and $|\omega_k(A_k)|=[A_k:H_0]$ when $R$ is finite. To test whether a class lies in $V_j$ it suffices to take the directions from any set of generators of $A_k$, since the translations commute and $\Delta_{\gamma+\eta}=\Delta_\gamma+\tau_\gamma\Delta_\eta$, $\Delta_{-\gamma}=-\tau_{-\gamma}\Delta_\gamma$.

\begin{example}\label{ex:triangle}
Over $\F_2$ take $R$ to consist of the upper triangular $3\times3$ matrices whose diagonal entries agree. The strictly upper triangular ideal $I$ satisfies $I^2=\F_2 E_{13}$ and $I^3=0$. Write
\[
 x=\lambda I_3+uE_{12}+vE_{23}+wE_{13},\qquad a=rE_{12}+sE_{23}+tE_{13}.
\]
Since $\lambda^2=\lambda$ in $\F_2$ and $2\lambda=0$, we have $x^2=\lambda I_3+uvE_{13}$ and hence $D_2(a)(x)=(us+rv+rs)E_{13}$. Thus all four classes in $I/I^2$ are periods modulo $I^2$. The choice of $t$ makes no difference, i.e., $\Phi_{2,2}=0$. Identify $I^2$ with $\F_2$ and use the coordinates $(\lambda,u,v)$ on $R/I^2$. The four obstructions are the functions
\[
                   0,\qquad v,\qquad u,\qquad u+v+1.
\]
Thus $\omega_2(E_{12}+I^2)+\omega_2(E_{23}+I^2)=u+v$, whereas $\omega_2(E_{12}+E_{23}+I^2)=u+v+1$. The function $u+v$ is missing. Thus the image of $\omega_2$ need not be a subgroup. None of these functions depends on $\lambda$, the only coordinate we would have kept had we used $R/I$ instead of $R/I^2$.

Only the zero function is unchanged by all translations in $u$ and $v$. Thus $H_2=A_2$ and $H_1=H_0=0$. Only the zero class lifts, and both choices of $t$ work. Since $|K_2(S,M_2)|=2$ and $|\omega_2(A_2)|=4$, the factors in \eqref{eq:liftcount} are $4/1$ and $2/4=1/2$. Thus $\Per_2(R)=I^2=\{0,E_{13}\}$, whereas $x^4=\lambda I_3$ gives $\Per_4(R)=I$.

Compare this with $R'=\F_2[X,Y]/(X^2,Y^2)$ and $I'=(X,Y)$. Again the residue field is $\F_2$ and the successive bimodules have dimensions two and one. Yet all eight elements of $I'$ have square zero and so are periods of squaring.
\end{example}

\begin{example}\label{ex:correct}
A coset can contain a period even when the representative we first choose is not a period. Let $R$ consist of the matrices over $\F_2$ of the form
\[
 x=\diag(\lambda,\lambda,\lambda,\mu)+uE_{12}+vE_{13}+zE_{34}+wE_{14}.
\]
The only nonzero product of two of these four standard basis matrices is $E_{13}E_{34}=E_{14}$. Hence the strictly upper triangular ideal $I$ satisfies $I^2=\F_2E_{14}$ and $I^3=0$. For $a=rE_{12}+sE_{13}+tE_{34}+\eta E_{14}$ we get
\[
 D_2(a)(x)=(\lambda+\mu)tE_{34}
                  +\big((\lambda+\mu)\eta+vt+sz+st\big)E_{14}.
\]
Thus $a+I^2\in A_2$ if and only if $t=0$. The image of the correction map $\Phi_{2,2}$ consists of the two functions $0$ and $(\lambda+\mu)E_{14}$. Neither cancels $zE_{14}$, as we see by putting $\lambda=\mu$ and $z=1$. Thus, among the classes with $t=0$, a lift exists precisely when $s=0$, and then the $E_{14}$-coefficient of the lifted period must be zero. When $s=t=0$ we may start with any $\eta$ and add $\eta E_{14}$ to $a$. For instance, $E_{12}+E_{14}$ represents the class $E_{12}+I^2\in A_2$ but is not a period. Adding $E_{14}$ gives the period $E_{12}$. No such correction is possible for $E_{13}$.

There are two obstructions and $|K_2(S,M_2)|=1$. Thus \eqref{eq:liftcount} gives $|A_3|=4\cdot1/2=2$. Since $R/I\cong\F_2\times\F_2$, we have $\Per_2(R)=A_3=\{0,E_{12}\}$.
\end{example}

\section{Square-zero extensions and perfect fields}\label{sec:perfect}

When $I^2=0$ the first step of the lifting procedure gives all the periods in $I$. With $S=R/I$, we have
\begin{equation}\label{eq:squarezero}
             \Per_n(R)\cap I=K_n(S,I).
\end{equation}
Indeed, for $a\in I$ every word in the expansion of $(x+a)^n$ containing two or more copies of $a$ is zero. If the two actions of $S$ on $I$ agree, the periods in $I$ are precisely the $a\in I$ for which $na=0$. If $S$ is semiprime, every period belongs to $I$ by Theorem~\ref{thm:main}. If $S$ is reduced, we have $\Nil(R)=I$ as well.

More generally, to have $u\in K_n(S,M)$ we must have $nu=0$ and $s^nu=us^n$ for every $s\in S$. Take $s=1$ in the definition and observe that
\begin{equation}\label{eq:telescoping}
                  sL_{n,s}(u)-L_{n,s}(u)s=s^nu-us^n.
\end{equation}
We shall see that a field is perfect if and only if these conditions suffice for every unital bimodule and every $n$.

For $q=4$, $\sigma(s)=s^2$ and $c=2$ in Example~\ref{ex:skew}, we have $\Per_6(R)=I$ but $\Per_2(R)\ne I$. By Theorem~\ref{thm:localexact}\textup{(ii)} this cannot happen over an infinite residue field of characteristic two. More generally, over an infinite field $K$ of characteristic $p>0$ we can replace $n$ by its $p$-part both in the commutation condition and in the computation of $K_n(K,M)$.

\begin{lemma}\label{lem:infinite}
Let $K$ be an infinite field of characteristic $p>0$ and let $M$ be a unital $K$-bimodule. Write $n=rm$, where $r=p^{v_p(n)}$ and $p\nmid m$. If $u\in M$ commutes with every $n^{\text{th}}$ power in $K$, then $u$ commutes with every $r^{\text{th}}$ power in $K$. Moreover, putting $T_s(u)=su-us$ for $s\in K$, we have
\begin{equation}\label{eq:kerpower}
          K_n(K,M)=K_r(K,M)=\bigcap_{s\in K}\ker T_s^{r-1}.
\end{equation}
\end{lemma}
\begin{proof}
Suppose that $u$ commutes with all the $n^{\text{th}}$ powers in $K$. Then $F=\{s\in K:su=us\}$ is a subfield containing these powers. Write $K^r$ for the subfield $\{s^r:s\in K\}$. Then $F\cap K^r$ contains all the $m^{\text{th}}$ powers in $K^r$. The interpolation at the end of the proof of Proposition~\ref{prop:perfectcenter}, applied to $K^r$ and $F\cap K^r$, gives $K^r\subseteq F$ since $p\nmid m$. For more on bounded root extensions see Anderson, Knopp and Lewin \cite[Corollary~2.2]{AKL} and the discussion in \cite{AXZ}.

Now $K\ltimes M$ is local with maximal ideal $M$ and residue field $K$. Applying Theorem~\ref{thm:localexact}\textup{(ii)} and \eqref{eq:squarezero} gives $K_n(K,M)=K_r(K,M)$. Finally, substituting left and right multiplication by $s$ for $X$ and $Y$ in the polynomial identity
\[
                  \sum_{i=0}^{r-1}X^iY^{r-1-i}=(X-Y)^{r-1}
                             \qquad\text{in }\F_p[X,Y]
\]
gives $L_{r,s}=T_s^{r-1}$. For $r=1$ both maps are the identity, even at $s=0$, with our convention $0^0=1$.
\end{proof}

\begin{samepage}
\begin{corollary}\label{cor:perfect}
Suppose that $I^c=0$ and $R/I=K$ is an infinite perfect field of characteristic $p>0$. Then the following are equivalent.
\begin{enumerate}
\item $R$ is nilperiod.
\item The left and right actions of $K$ on $I/I^2$ coincide.
\item $\Per_{p^{c-1}}(R)=I$.
\end{enumerate}
If $R$ itself has characteristic $p$, we may replace $p^{c-1}$ by $p^{\lceil\log_p c\rceil}$ in (iii).
\end{corollary}
\end{samepage}
\begin{proof}
If $R$ is nilperiod, each $a\in I$ is a period for some $n$ depending on $a$. Thus $a+I^2$ commutes with every $n^{\text{th}}$ power in $K$. Lemma~\ref{lem:infinite} and the surjectivity of Frobenius give (ii). Theorem~\ref{thm:uniform} with $h=p$ and $d=1$ gives (iii) in either form, and (iii) implies (i).
\end{proof}

In Corollary~\ref{cor:perfect} we need $K$ to be both infinite and perfect, even when $I^2=0$. For $q=4$, $c=2$ and $\sigma(s)=s^2$ in Example~\ref{ex:skew}, the ring is nilperiod but the two actions differ. In Example~\ref{ex:nonuniform} the field is infinite and imperfect, and the ring is nilperiod but no one exponent works for $I$.

\begin{example}\label{ex:nonuniform}
Let $K=\F_p(t)$. For $j\geq1$ give $V_j=K[\epsilon]/(\epsilon^{p^j})$ its usual left action and put $u\cdot f(t)=u f(t+\epsilon)$. This is well defined since $g(t+\epsilon)$ is a unit for every nonzero polynomial $g(t)$, its constant term in $\epsilon$ being $g(t)\ne0$.

To identify $V_j$, write $K\otimes_{\F_p}K$ as the localization of $K[T]$ obtained by inverting the nonzero elements of $\F_p[T]$, where $T=1\otimes t$. The kernel of multiplication is generated by $T-t$. Factoring out the ideal generated by $(T-t)^{p^j}$ gives $V_j$, with $\epsilon=T-t$, since all the denominators are already units in $V_j$. Thus $V_j$ is the bimodule of principal parts of order $p^j-1$ over $\F_p$ (see \cite[Tag 0H90]{Stacks}). Let $M=\bigoplus_{j\geq1}V_j$ and $R=K\ltimes M$. Put $\alpha=v_p(n)$ and $r=p^\alpha$. We have
\begin{equation}\label{eq:exact}
                \Per_n(R)=\bigoplus_{j\geq1}
                     \{u\in V_j:\epsilon^{r-1}u=0\}.
\end{equation}
Indeed, on $V_j$ the operator $T_{f(t)}$ of Lemma~\ref{lem:infinite} is multiplication by $f(t)-f(t+\epsilon)$. This difference is divisible by $\epsilon$, and for $f(t)=t$ it is $-\epsilon$. Now apply \eqref{eq:squarezero} and \eqref{eq:kerpower}.

For the element $1$ of the $j^{\text{th}}$ summand to be a period we need $r-1\geq p^j$, i.e., $\alpha\geq j+1$. Thus the least exponent for this element is $p^{j+1}$. Every element of $M$ has finite support, so $R$ is nilperiod. Yet no one exponent works for all of $M$.
\end{example}

Notice that $u=1$ in $V_1$ commutes with all the $p^{\text{th}}$ powers in $K$, since $f(t+\epsilon)^p=f(t)^p$ in $V_1$. Yet $pu=0$ and $L_{p,t}(u)=(-\epsilon)^{p-1}\ne0$. This can happen over every imperfect field of characteristic $p$. For $n=p$ the least possible dimension of such a bimodule is $p$.

\begin{theorem}\label{thm:perfectiff}
A field $K$ is perfect if and only if, for every unital $K$-bimodule $M$ and every positive integer $n$,
\begin{equation}\label{eq:fieldtest}
       K_n(K,M)=\{u\in M:nu=0\text{ and }s^nu=us^n\text{ for all }s\in K\}.
\end{equation}
In characteristic $p>0$ it suffices to test \eqref{eq:fieldtest} at $n=p$ for every unital $K$-bimodule. More generally, suppose that $K$ is imperfect and $n=rm$, where $r=p^\alpha$, $\alpha\geq1$ and $p\nmid m$. The least dimension of a unital $K$-bimodule for which \eqref{eq:fieldtest} fails is $r$, whether we take the dimension on the left or on the right.
\end{theorem}
\begin{proof}
One inclusion follows from \eqref{eq:telescoping} and $s=1$. Suppose that $K$ is perfect and $u$ belongs to the right side of \eqref{eq:fieldtest}. If $n$ is invertible in $K$, then $nu=0$ gives $u=0$. Otherwise write $n=pn'$, where $p$ is the characteristic of $K$. Given $s\in K$, choose $t\in K$ with $t^p=s$. Then $s^{n'}=t^n$ commutes with $u$ and hence with each summand of $L_{n',s}(u)$. Grouping the summands of $L_{n,s}(u)$ into $p$ blocks of length $n'$ gives
\[
 L_{n,s}(u)=\sum_{i=0}^{p-1}s^{in'}L_{n',s}(u)s^{(p-1-i)n'}
            =p s^{(p-1)n'}L_{n',s}(u)=0.
\]

Suppose now that $K$ is imperfect and hence infinite. For $n=rm$ as in the statement put $K^r=\{s^r:s\in K\}$. By Lemma~\ref{lem:infinite} we may replace $n$ by $r$ on both sides of \eqref{eq:fieldtest}. If equality fails, some $u\in M$ commutes with every $r^{\text{th}}$ power in $K$ but does not belong to $K_r(K,M)$. By \eqref{eq:kerpower} there is an $s\in K$ for which
\[
       T_s^r u=s^r u-us^r=0,\qquad T_s^{r-1}u=L_{r,s}(u)\ne0.
\]
Now $T_s$ is $K$-linear on either side. In a dependence among $u,T_su,\ldots,T_s^{r-1}u$, let the first nonzero coefficient be that of $T_s^iu$. Applying $T_s^{r-1-i}$ gives a nonzero scalar multiple of $T_s^{r-1}u$ equal to zero. Thus these vectors are independent and $\dim_K M\geq r$ on either side.

To attain the bound choose $t\in K\setminus K^p$. We shall make the two actions agree on $K^r$ and differ at $t$. To this end we seek a subfield $F$ containing $K^r$ for which $1,t,\ldots,t^{r-1}$ form a basis of $K$. First take $r=p$. The union of a nonempty chain of subfields containing $K^p$ but missing $t$ is another such subfield. By Zorn's lemma choose a maximal one, say $F$. Each $x\in K\setminus F$ has degree $p$ over $F$. Indeed, its minimal polynomial divides $X^p-x^p=(X-x)^p$ and hence is $(X-x)^j$ in $K[X]$ for some $1\leq j\leq p$. If $j<p$, the coefficient $-jx$ puts $x$ in $F$. By maximality $t\in F(x)$, so $F(t)=F(x)$ since both have degree $p$ over $F$. Thus $K=F(t)$.

For the induction step suppose $K=E(t)$, $[K:E]=p^{\alpha-1}$ and $K^{p^{\alpha-1}}\subseteq E$, where $\alpha>1$. Then $t^{p^{\alpha-1}}\in E\setminus E^p$, for otherwise the injectivity of Frobenius would give $t^{p^{\alpha-2}}\in E$, contrary to $[K:E]=p^{\alpha-1}$. Apply the preceding paragraph to $E$ and $t^{p^{\alpha-1}}$. We get $E=F(t^{p^{\alpha-1}})$ with $[E:F]=p$ and $E^p\subseteq F$. Hence $K=F(t)$, $[K:F]=r$ and $K^r\subseteq F$, as desired.

Give $M=K\otimes_F K$ its usual left action on the first factor and right action on the second. Its dimension on either side is $r$. For $u=1\otimes1$ we have $ru=0$ and $s^ru=us^r$ for every $s\in K$, since $s^r\in K^r\subseteq F$. Yet
\[
          L_{r,t}(u)=\sum_{i=0}^{r-1}t^i\otimes t^{r-1-i}\ne0,
\]
since applying the $F$-linear functional dual to $1$ in the basis $1,t,\ldots,t^{r-1}$ on the first factor and the identity on the second leaves $t^{r-1}\ne0$. Taking $r=p$ shows that the test at $n=p$ alone suffices.
\end{proof}

For $K=\F_p(t)$ take $F=K^r=\F_p(t^r)$. The map $f\otimes g\mapsto f(t)g(t+\epsilon)$ identifies $K\otimes_F K$ with $V_\alpha$ of Example~\ref{ex:nonuniform}. Indeed, $t^r=(t+\epsilon)^r$, the image contains $\epsilon$, and both sides have dimension $r$ on the left.

For a semisimple Artinian ring the only obstructions to the equality in \eqref{eq:fieldtest} come from the field factors.

\begin{corollary}\label{cor:artinian}
Let $S$ be a semisimple Artinian ring and fix $n\geq1$. Then
\[
     K_n(S,M)=\{u\in M:nu=0\text{ and }s^nu=us^n\text{ for all }s\in S\}
\]
for every unital $S$-bimodule $M$ if and only if each simple factor of $S$ which is a field of characteristic dividing $n$ is perfect. The equality holds for every $n$ and every such $M$ if and only if all the field factors are perfect.
\end{corollary}
\begin{proof}
The necessity follows from Theorem~\ref{thm:perfectiff} by letting $S$ act through a field factor. Conversely, take $u$ on the right. For any idempotent $e$ take $s=e$. Since $e^n=e$, we get $eu=ue$. In particular, $u$ commutes with the identity $e_i$ of each simple factor, so $u=\sum_i e_iue_i$. Thus we may work in one simple factor at a time.

Suppose first that $S=M_\ell(F)$, where $F$ is a division ring and $\ell>1$. For $i\ne j$ and $\lambda\in F$, both $E_{ii}+\lambda E_{ij}$ and $E_{ii}$ are idempotents. Thus $u$ commutes with their difference $\lambda E_{ij}$ and hence also with $(\lambda E_{ij})E_{ji}=\lambda E_{ii}$. Consequently $u$ commutes with all of $S$, so $L_{n,s}(u)=ns^{n-1}u=0$. The argument with the standard basis matrices works over any ring with unity.

For a field use Theorem~\ref{thm:perfectiff} or, if $n$ is invertible, $nu=0$. Now let $D$ be a noncommutative division ring. In characteristic zero, $nu=0$ gives $u=0$. In positive characteristic $C=\{s\in D:su=us\}$ is a division subring, since $su=us$ gives $s^{-1}u=us^{-1}$ for $s\ne0$. Since $D$ is noncommutative and $C$ contains every $n^{\text{th}}$ power, Faith's theorem \cite{Faith} gives $C=D$ (see also \cite{HersteinFaith}). Thus $L_{n,s}(u)=ns^{n-1}u=0$. The reverse inclusion follows from \eqref{eq:telescoping} and $s=1$.
\end{proof}

Thus if $K$ is imperfect of characteristic $p$, the criterion fails for $K$ at $n=p$ but holds for $M_2(K)$ for every $n$.

For a finite ring $R$ with unity and Jacobson radical $J$, put $M=\{u\in J:Ju=uJ=0\}$. Since $M^2=0$ and the actions of $R$ on $M$ factor through $R/J$, we can use $R/J$ in place of $R/M$ in \eqref{eq:squarezero}. The field factors of $R/J$ are perfect, so Corollary~\ref{cor:artinian} gives
\[
   \Per_n(R)\cap M=K_n(R/J,M)
      =\{u\in M:nu=0\text{ and }x^nu=ux^n\text{ for all }x\in R\}.
\]

If $H^2=0$ for an ideal $H$ of $A$ with $A/H$ semiprime, the same argument gives, for $\ell\geq2$,
\[
               \Per_n(M_\ell(A))=\{zI_\ell:z\in H\cap Z(A),\ nz=0\}.
\]
By \eqref{eq:identity} a period commutes with every $n^{\text{th}}$ power, hence with every idempotent. The argument with $E_{ii}+aE_{ij}$ in Corollary~\ref{cor:artinian} shows that it commutes with every matrix. Thus it is $zI_\ell$ for some central nilpotent $z$. Its image $z+H$ is a central nilpotent in $A/H$ and hence generates a nilpotent ideal. Since $A/H$ is semiprime, $z\in H$. Now $(X+zI_\ell)^n-X^n=nzX^{n-1}$, which vanishes for all $X$ if and only if $nz=0$.

\subsection*{Perfect residue fields and common exponents}

Suppose $R$ is nilperiod, $I^c=0$ and $K=R/I$ is a field of characteristic $p>0$. If $I/I^2$ is finitely generated as a $K$-bimodule, there is an $n$ for which $\Per_n(R)=I$, whether or not $K$ is perfect. Indeed, choose a lift in $I$ of each of a finite set of generators. Take a common multiple $m$ of the exponents for these lifts. Then $s^m$ commutes with each generator for every $s\in K$, and hence with every element of $I/I^2$, since $K$ is commutative. By Theorem~\ref{thm:uniform} we have $\Per_{mp^{c-1}}(R)=I$.

Over every imperfect field a direct sum of the bimodules in the proof of Theorem~\ref{thm:perfectiff} gives a nilperiod ring with no common exponent, as in Example~\ref{ex:nonuniform}.

\begin{corollary}\label{cor:perfectuniform}
For a field $K$ of characteristic $p>0$ the following are equivalent.
\begin{enumerate}
\item $K$ is perfect.
\item If $R$ is a nilperiod ring with unity and $I$ is a nilpotent ideal of $R$ with $R/I\cong K$, then $\Per_n(R)=I$ for some $n$.
\item The assertion in \textup{(ii)} holds whenever $I^2=0$.
\end{enumerate}
\end{corollary}
\begin{proof}
Suppose that $K$ is perfect. If $K$ is finite, apply Theorem~\ref{thm:localexact}\textup{(i)}. If $K$ is infinite, apply Corollary~\ref{cor:perfect}. This gives (ii), which implies (iii).

Suppose now that $K$ is imperfect. Fix $t\in K\setminus K^p$. For each $j\geq1$ the proof of Theorem~\ref{thm:perfectiff} gives a subfield $F_j$ containing $K^{p^j}$ with $K=F_j(t)$ and $[K:F_j]=p^j$. Put
\[
 M_j=K\otimes_{F_j}K,\qquad I=\bigoplus_{j\geq1}M_j,\qquad R=K\ltimes I.
\]
We identify $I$ with the ideal $0\oplus I$. On $M_j$ we have
\[
       T_s^{p^j}=0\quad(s\in K),\qquad
       T_t^{p^j-1}(1\otimes1)\ne0.
\]
Indeed, $s^{p^j}$ acts alike on the two sides, and the last inequality is just the calculation at the end of the proof of Theorem~\ref{thm:perfectiff}. By \eqref{eq:squarezero} and \eqref{eq:kerpower}, the element $1\otimes1$ of the $j^{\text{th}}$ summand is a period of $P_n$ precisely when $p^{v_p(n)}-1\geq p^j$, i.e., when $p^{j+1}\mid n$. Each element of $I$ has finite support, so some power of $p$ works for it. Thus $R$ is nilperiod, yet no one exponent works for $I$.
\end{proof}

The dimensions of the summands in this construction are unbounded. If the square-zero maximal ideal has finite dimension over an infinite residue field of characteristic $p>0$, the least power of $p$ strictly greater than this dimension works for all the periods at once. Here we need not assume that the ring is nilperiod.

\begin{corollary}\label{cor:finiteperiodbound}
Suppose that $I^2=0$ and $K=R/I$ is an infinite field of characteristic $p>0$. Let $D\geq1$ be the finite dimension of $I$ over $K$ on the left or on the right. If $q$ is the least power of $p$ strictly greater than $D$, then
\[
                       \bigcup_{n\geq1}\Per_n(R)=\Per_q(R).
\]
For every imperfect field $K$ and every $D\geq1$ this bound is best possible.
\end{corollary}
\begin{proof}
Let $0\ne u\in\Per_n(R)$. Then $u\in I$ and, by \eqref{eq:squarezero} and \eqref{eq:kerpower}, we have $T_s^{r-1}u=0$ for every $s\in K$, where $r=p^{v_p(n)}$. Since $u\ne0$, we have $r>1$. Fix $s\in K$ and let $j$ be the least positive integer for which $T_s^ju=0$. Since $T_s$ is linear for either scalar action, $u,T_su,\ldots,T_s^{j-1}u$ are independent on either side, as in the proof of Theorem~\ref{thm:perfectiff}. Thus $j\leq D\leq q-1$, so $T_s^{q-1}u=0$ for every $s\in K$. Applying \eqref{eq:kerpower} once more gives $u\in\Per_q(R)$. The other inclusion is immediate.

Suppose now that $K$ is imperfect. As in the proof of Theorem~\ref{thm:perfectiff}, choose $t\in K$ and a subfield $F$ containing $K^q$ with $K=F(t)$ and $[K:F]=q$. In $K\otimes_F K$ put $\epsilon=1\otimes t-t\otimes1$. Then $\epsilon^q=0$ and $\epsilon$ generates $K\otimes_F K$ as a left $K$-algebra. Comparing dimensions gives $K\otimes_F K\cong K[X]/(X^q)$ with $X$ mapping to $\epsilon$.

Put $M=(K\otimes_F K)/(\epsilon^D)$ and take $R=K\ltimes M$. The dimension of $M$ on the left is $D$, and so is its dimension on the right, since interchanging the factors sends $\epsilon$ to $-\epsilon$. For each $s\in K$, $T_s$ acts on $M$ by multiplication by $s\otimes1-1\otimes s$, a multiple of $\epsilon$ since $s\in F[t]$. In particular $T_t$ acts by multiplication by $-\epsilon$. Thus $(0,1)$ is a period of $P_n$ if and only if $p^{v_p(n)}-1\geq D$. Equivalently, $q\mid n$. Since $\epsilon^{q-1}=0$ in $M$, every element of $M$ is a period of $P_q$. This proves sharpness.
\end{proof}

\clearpage
\pdfbookmark[1]{Disclosure of AI Use}{disclosure}
\subsection*{Disclosure of AI Use}
The author used GPT-6.3 Astra (OpenAI) to help check and refine mathematical arguments, develop examples, and revise the exposition. The author is responsible for the contents of this paper.

\pdfbookmark[1]{References}{bib}


\small
\begin{thebibliography}{99}
\raggedright
\setlength{\itemsep}{1.15pt plus 0.5pt minus 0.5pt}

\bibitem{AlMaktry}
A.~A.~A. Al-Maktry and S.~F. El-Deken,
\emph{Polynomial functions on a class of finite non-commutative rings}, \href{https://arxiv.org/abs/2409.10208v3}{arXiv:2409.10208v3}, July 16, 2026.

\bibitem{AKL}
D.~D. Anderson, K.~R. Knopp and R.~L. Lewin,
\href{https://doi.org/10.1006/jabr.1994.1201}{\emph{Almost B\'ezout domains, II}},
J. Algebra \textbf{167} (1994), 547--556.

\bibitem{AXZ}
D.~D. Anderson, S. Xing and M. Zafrullah,
\href{https://doi.org/10.1080/00927872.2020.1797069}{\emph{Almost discrete valuation domains}},
Comm. Algebra \textbf{49} (2021), no.~1, 173--184. See also \href{https://arxiv.org/abs/1912.02304}{arXiv:1912.02304}.

\bibitem{Badawi}
A. Badawi,
\href{https://doi.org/10.1080/00927879708825906}{\emph{On abelian $\pi$-regular rings}},
Comm. Algebra \textbf{25} (1997), no.~4, 1009--1021.

\bibitem{Bell}
H.~E. Bell,
\href{https://www.math.okayama-u.ac.jp/mjou/mjou1-46/mjou_pdf/mjou_27/mjou_27_001.pdf}{\emph{On commutativity and structure of periodic rings}},
Math. J. Okayama Univ. \textbf{27} (1985), 1--3.

\bibitem{Burnette}
C. Burnette,
\href{https://gradmath.org/wp-content/uploads/2025/07/GJM2025-Burnette.pdf}{\emph{On power maps over periodic rings}},
Graduate J. Math. \textbf{10} (2025), no.~1, 5--16.

\bibitem{ChenSheibani}
H. Chen and M. Sheibani,
\href{https://imar.ro/journals/Mathematical_Reports/Pdfs/2016/4/8.pdf}{\emph{Periodicity and $J$-clean-like rings}},
Math. Rep. (Bucur.) \textbf{18}(68) (2016), no.~4, 515--533.

\bibitem{Corbas}
B. Corbas,
\href{https://gdz.sub.uni-goettingen.de/fulltext/PPN235181684_0181/00000007}{\emph{Rings with few zero divisors}},
Math. Ann. \textbf{181} (1969), 1--7.

\bibitem{DKM}
D. Dol\v{z}an, I. Klep and P. Moravec,
\href{https://doi.org/10.1007/s00605-009-0142-y}{\emph{Finite rings in which commutativity is transitive}},
Monatsh. Math. \textbf{162} (2011), 143--155.

\bibitem{Faith}
C. Faith,
\href{https://doi.org/10.2307/2032714}{\emph{Algebraic division ring extensions}},
Proc. Amer. Math. Soc. \textbf{11} (1960), 43--53.

\bibitem{Felzenszwalb}
B. Felzenszwalb,
\href{https://doi.org/10.2307/2043799}{\emph{Derivations in prime rings}},
Proc. Amer. Math. Soc. \textbf{84} (1982), no.~1, 16--20.

\bibitem{Hannah}
J. Hannah,
\href{https://doi.org/10.1017/S001708950000478X}{\emph{Quotient rings of semiprime rings with bounded index}},
Glasgow Math. J. \textbf{23} (1982), no.~1, 53--64.

\bibitem{HersteinFaith}
I.~N. Herstein,
\href{https://doi.org/10.4153/CMB-1975-109-9}{\emph{On a result of Faith}},
Canad. Math. Bull. \textbf{18} (1975), no.~4, 609.

\bibitem{Jacobson}
N. Jacobson,
\emph{Structure theory for algebraic algebras of bounded degree},
Ann. of Math. (2) \textbf{46} (1945), 695--707.

\bibitem{Klein}
A.~A. Klein,
\emph{Rings of bounded index},
Comm. Algebra \textbf{12} (1984), no.~1--2, 9--21.

\bibitem{KleinSum}
A.~A. Klein,
\href{https://doi.org/10.1007/BF02937505}{\emph{The sum of nil one-sided ideals of bounded index of a ring}},
Israel J. Math. \textbf{88} (1994), 25--30.

\bibitem{Lam}
T.~Y. Lam,
\emph{A First Course in Noncommutative Rings}, 2nd ed.,
Graduate Texts in Mathematics, vol.~131, Springer-Verlag, New York, 2001.

\bibitem{Levitzki}
J. Levitzki,
\href{https://doi.org/10.1090/S0002-9939-1950-0035758-5}{\emph{A theorem on polynomial identities}},
Proc. Amer. Math. Soc. \textbf{1} (1950), 334--341.

\bibitem{Lopatin04}
A.~A. Lopatin,
\href{https://doi.org/10.1081/AGB-120037420}{\emph{The algebra of invariants of $3\times 3$ matrices over a field of arbitrary characteristic}},
Comm. Algebra \textbf{32} (2004), no.~7, 2863--2883.

\bibitem{Lopatin}
A.~A. Lopatin,
\href{https://doi.org/10.1080/00927870500243254}{\emph{Relatively free algebras with the identity $x^3=0$}},
Comm. Algebra \textbf{33} (2005), no.~10, 3583--3605.

\bibitem{Marks}
G. Marks,
\href{https://doi.org/10.1016/S0021-8693(03)00301-6}{\emph{A taxonomy of $2$-primal rings}},
J. Algebra \textbf{266} (2003), no.~2, 494--520.

\bibitem{Nada}
I. Nada,
\href{https://doi.org/10.1017/S0004972700004603}{\emph{On a centre-like subset of a ring without nil ideals}},
Bull. Austral. Math. Soc. \textbf{34} (1986), no.~1, 149--151.

\bibitem{Nagata}
M. Nagata,
\href{https://doi.org/10.2969/jmsj/00430296}{\emph{On the nilpotency of nil-algebras}},
J. Math. Soc. Japan \textbf{4} (1952), 296--301.

\bibitem{Nielsen}
P.~P. Nielsen,
\href{https://doi.org/10.1016/j.jpaa.2012.12.002}{\emph{Bootstrapping the bounded nilradical}},
J. Pure Appl. Algebra \textbf{217} (2013), 1711--1715.

\bibitem{NielsenSzabo}
P.~P. Nielsen and S. Szabo,
\href{https://doi.org/10.1142/S0219498824501731}{\emph{When nilpotent elements generate nilpotent ideals}},
J. Algebra Appl. \textbf{23} (2024), 2450173, 32~pp.

\bibitem{Ohori}
M. \^Ohori,
\href{https://www.math.okayama-u.ac.jp/mjou/mjou1-46/mjou_pdf/mjou_27/mjou_27_049.pdf}{\emph{On strongly $\pi$-regular rings and periodic rings}},
Math. J. Okayama Univ. \textbf{27} (1985), 49--52.

\bibitem{Ragh}
R. Raghavendran,
\href{https://www.numdam.org/item/CM_1969__21_2_195_0/}{\emph{Finite associative rings}},
Compositio Math. \textbf{21} (1969), 195--229.

\bibitem{Riley}
D.~M. Riley,
\href{https://doi.org/10.1016/j.jalgebra.2017.01.026}{\emph{When is a power of the Frobenius map on a noncommutative ring a homomorphism?}},
J. Algebra \textbf{479} (2017), 159--172.

\bibitem{Stacks}
The Stacks Project Authors, \emph{The Stacks Project}, Tag 0H90, \url{https://stacks.math.columbia.edu/tag/0H90}, accessed December 28, 2026.

\bibitem{Szabo}
S. Szabo,
\href{https://doi.org/10.1080/00927872.2018.1503284}{\emph{Some minimal rings related to $2$-primal rings}},
Comm. Algebra \textbf{47} (2019), no.~3, 1287--1298.

\bibitem{Wyss}
W. Wyss,
\href{https://arxiv.org/abs/1707.03861}{\emph{Two non-commutative binomial theorems}},
arXiv:1707.03861, 2017.

\bibitem{Zabek}
\'S. Z\k{a}bek,
\href{https://dlibra.umcs.lublin.pl/Content/30641/PDF/czas4050_10_1956_3.pdf}{\emph{Sur la p\'eriodicit\'e modulo $m$ des suites de \mbox{nombres $\binom{n}{k}$}}},
Ann. Univ. Mariae Curie-Sk\l odowska Sect. A \textbf{10} (1956), 37--47.
\end{thebibliography}
\end{document}